\documentclass[a4paper]{amsart}

\usepackage[utf8]{inputenc} 
\usepackage[british]{babel} 
\usepackage{culmus} 
\usepackage{dsfont}

\usepackage{hyperref}

\begin{hyphenrules}{british}
\end{hyphenrules}

\usepackage{graphicx} 
\usepackage{booktabs} 
\usepackage{array} 
\usepackage{paralist} 
\usepackage{verbatim} 
\usepackage{subfig} 
\usepackage{scalerel,stackengine} 
\usepackage{bmpsize}
\usepackage{amssymb}
\usepackage{mathtools}
\usepackage{amsmath}	
\usepackage{amssymb}
\usepackage{amsthm}
\usepackage[mathcal]{eucal}
\usepackage{graphicx}
\usepackage{faktor} 
\usepackage{mathrsfs} 
\usepackage[all, cmtip]{xy} 
\usepackage{systeme}
\usepackage[titletoc]{appendix}
\usepackage{leftindex}
\usepackage{enumitem}
\usepackage{appendix}
\usepackage{yhmath} 

\theoremstyle{plain}
\newtheorem{theorem}[subsection]{Theorem}
\newtheorem{lemma}[subsection]{Lemma}
\newtheorem{proposition}[subsection]{Proposition}
\newtheorem{corollary}[subsection]{Corollary}

\theoremstyle{definition}
\newtheorem{definition}[subsection]{Definition}

\theoremstyle{remark}

\newtheorem{remark}[subsection]{Remark}

\stackMath
\newcommand\reallywidehat[1]{%
\savestack{\tmpbox}{\stretchto{%
  \scaleto{%
    \scalerel*[\widthof{\ensuremath{#1}}]{\kern-.6pt\bigwedge\kern-.6pt}%
    {\rule[-\textheight/2]{1ex}{\textheight}}
  }{\textheight}%
}{0.5ex}}%
\stackon[1pt]{#1}{\tmpbox}%
}
\newcommand{\pullback}[4]{{#1 \leftindex_{#2}{\times}_{#3} #4}}
\newcommand{\la}{\langle}

\newcommand{\ra}{\rangle}
\usepackage{color}

\DeclareSymbolFont{alephbet}{HE8}{frank}{m}{n}
\SetSymbolFont{alephbet}{bold}{HE8}{frank}{b}{n}
\DeclareMathSymbol{\samech}{\mathord}{alephbet}{"F1}
\DeclareMathSymbol{\mem}{\mathord}{alephbet}{"EE}

\usepackage{chngcntr}
\counterwithin*{equation}{section}

\def\pullback{
 \ar@{-}[]+R+<4pt,-3pt>;[]+RD+<4pt,-6pt>%
 \ar@{-}[]+D+<3pt,-6pt>;[]+RD+<4pt,-6pt>}

\def\pushout{%
  \ar@{-}[]+U+<-2pt,5pt>;[]+LU+<-4pt,5pt>
  \ar@{-}[]+L+<-4pt,2pt>;[]+LU+<-4pt,5pt>}
\begin{document}

\title[A six-term exact sequence for Schreier extensions of monoids]{A six-term exact sequence for Schreier extensions of monoids}
\author[S. Ambra]{Stefano Ambra}
\address[Stefano Ambra]{Dipartimento di Matematica ``Federigo Enriques'', Universit\`{a} degli Studi di Milano, Via Saldini 50, 20133 Milano, Italy}
\thanks{} \email{stefano.ambra@unimi.it}

\author[N. Martins-Ferreira]{Nelson Martins-Ferreira}
\address[Nelson Martins-Ferreira]{ESTG, CDRSP, Instituto Polit\'{e}cnico de Leiria,
Leiria, Portugal}
\thanks{}
\email{martins.ferreira@ipleiria.pt}

\author[A. Montoli]{Andrea Montoli}
\address[Andrea Montoli]{Dipartimento di Matematica ``Federigo Enriques'', Universit\`{a} degli Studi di Milano, Via Saldini 50, 20133 Milano, Italy}
\thanks{} \email{andrea.montoli@unimi.it}

\author[A. Patchkoria]{Alex Patchkoria}
\address[Alex Patchkoria]{A.Razmadze Mathematical Institute, Ivane Javakhishvili Tbilisi State University,
Tamarashvili Str. 6, Tbilisi 0177, Georgia} \email{alex.patchkoria@tsu.ge}

\author[M. Sobral]{Manuela Sobral}
\address[Manuela Sobral]{CMUC and Departamento de
Matem\'atica, Universidade de Coimbra, 3001--501 Coimbra,
Portugal} \email{sobral@mat.uc.pt}



\begin{abstract}
We define crossed Schreier extensions of a monoid $M$ by a commutative and cancellative monoid $A$ and show that the set of equivalence classes of crossed Schreier extensions of $M$ by $A$ inducing the same $M$-semimod- ule structure on $A$ has a canonical commutative monoid structure. Starting from a suitable Schreier extension of cancellative $M$-semimodules, we build a six-term exact sequence of commutative monoids by means of Schreier extensions and crossed Schreier extensions.
\end{abstract}

\date{\today}
\maketitle

\section{Introduction}
In \cite{Holt}, the author introduced the notion of crossed sequence of groups and used it to give an interpretation, in terms of exact sequences, of the Eilenberg-Mac Lane cohomology of groups \cite{EML I}. A crossed sequence is an exact sequence
\[ \xymatrix{ 0 \ar[r] & A \ar[r] & B \ar[r]^{\delta} & C \ar[r] & G \ar[r] & 0 } \]
of groups and group homomorphisms such that the morphism $\delta$, together with a given action of $C$ on $B$, forms a crossed module in the sense of \cite{whitehead_1}. When such a crossed sequence is given, one can prove that the action of $C$ on $B$ always induces a $G$-module structure on $A$. Holt observed that, with an appropriate Baer sum construction, the set of equivalence classes of crossed sequences of a group $G$ by an abelian group $A$ inducing the same $G$-module structure on $A$ becomes an abelian group, that he denotes $H^3(G, A)^\ast.$ Similarly, it is shown in \cite{Holt} that by considering higher crossed $n$-sequences (defined inductively) one obtains abelian groups $H^n(G,A)^\ast$ for $n\geq 4,$ and that, starting from any short exact sequence of $G$-modules, one can connect the so-defined abelian groups together in a long exact sequence: using this, and the fact that $H^n(G,A)^\ast=0$ for all $n\geq 3$ whenever the $G$-module $A$ is injective, one concludes that the $H^n(G, A)^\ast$'s are isomorphic to the Eilenberg-Mac Lane cohomology groups $H^n(G,A)$, giving an interpretation of the latter in terms of exact sequences.

In light of this result, various attempts have been made to also study extensions of monoids by a cohomological perspective. A key notion in this respect is that of Schreier extension of monoids, first considered in \cite{Redei}. Aiming at a cohomological interpretation of Schreier extensions, Patchkoria introduced in \cite{Patchkoria77other, Patchkoria77} a cohomology theory for monoids (with coefficients in semimodules, i.e. pairs $(A,\varphi)$ where $A$ is a commutative monoid and $\varphi\colon M\to\mathrm{End}(A)$ is an action of a monoid $M$ on $A$) that generalizes the Eilenberg-Mac Lane group cohomology, and proved (see \cite{Patchkoria77other, PatchkoriaII}) that the second cohomology monoids of this theory admit an interpretation in terms of equivalence classes of Schreier extensions. Later, the same author considered another cohomology theory (described in \cite{PatchkoriaI}) for monoids with coefficients in semimodules, which is more suitable for topological applications, and for which the second cohomology monoids can be interpreted by means of Schreier extensions when the coefficients are cancellative.

Unlike the Eilenberg-Mac Lane cohomology of groups, the two cohomology theories \cite{Patchkoria77, PatchkoriaI} for monoids with coefficients in semimodules do not yet have a full interpretation in terms of exact sequences. With the goal of obtaining such an interpretation in mind, we consider sequences of monoids of the form
\[ \xymatrix{ A \ar@{>->}[r]^-\alpha & B \ar[r]^{\delta} & C \ar@{->>}[r]^-\pi & M, } \]
which are exact in the sense that the two sequences $(\alpha,\beta),$ $(\gamma,\pi)$ arising from any image factorization
\[ \xymatrix{ A \ar@{>->}[r]^{\alpha} & B \ar[rr]^{\delta} \ar@{->>}[dr]_{\beta} & & C \ar@{->>}[r]^{\pi} & M \\
& & N \ar@{>->}[ur]_{\gamma} & & } \]
of $\delta$ are short exact sequences (meaning that $\alpha$ is a kernel of $\beta$ and $\beta$ is a cokernel of $\alpha,$ and similarly for $(\gamma,\pi)$), and such that the morphism $\delta$, together with a given monoid action of $C$ on $B$, forms a crossed semimodule in the sense of \cite{JS}. An important difference with the case of groups is that, in general, the action of $C$ on $B$ does not induce an $M$-semimodule structure on $A$. However, we can prove that this happens if $A$ and $N$ are cancellative and the two short exact sequences $(\alpha,\beta),$ $(\gamma,\pi)$ are Schreier extensions: we call \emph{crossed Schreier extensions} those exact sequences satisfying these assumptions. Applying appropriate pullback and push forward constructions to crossed Schreier extensions, we show that the set of equivalence classes of crossed Schreier extensions of a monoid $M$ by a commutative monoid $A$ inducing the same $M$-semimodule structure on $A$ has a canonical commutative monoid structure, that can be seen as a generalization of the classical Baer sum.

Eventually, denoting with $\mathrm{SExt}_{reg}(M,A)$ the commutative monoid of equivalence classes of regular Schreier extensions of $M$ inducing the trivial action on a commutative monoid $A,$ and with ${\mathrm{SExt}}^2_{reg}(M,A)$ the commutative monoid of equivalence classes of regular Schreier $2$-extensions of $M$ by $A$ (a particular class of crossed Schreier extensions which can be considered in the case of trivial actions), we are able to exhibit a six-term exact sequence
\begin{equation*}
\begin{aligned}
\xymatrixcolsep{1.5pc}
\xymatrix{
{\mathrm{SExt}_{reg}(M,A)} \ar[r]^-{f^\ast} &{\mathrm{SExt}_{reg}(M,A')}\ar[r]^-{g^\ast}  &{\mathrm{SExt}_{reg}(M,A'')} \ar[dl]_-h  &\ \\
&{\mathrm{SExt}^2_{reg}(M,A)} \ar[r]_-{f^\ast}  &{\mathrm{SExt}^2_{reg}(M,A')} \ar[r]_-{g^\ast} &{\mathrm{SExt}^2_{reg}(M,A'')}
}
\end{aligned}
\end{equation*}
arising from any suitable Schreier extension
\[ \xymatrix{A \ar@{>->}[r]^-{f} &{A'} \ar@{->>}[r]^-{g} &{A''} } \]
of cancellative $M$-semimodules. The prolongation of such sequence using higher crossed Schreier $n$-extensions and the comparison with the long exact sequences related to the cohomology theories of \cite{Patchkoria77, PatchkoriaI} is material for future work.

\section{General properties of Schreier extensions} \label{section Schreier ext}
Recall from \cite{Redei} that a Schreier extension of monoids is a sequence

\begin{equation} \label{eqn:Sext}
\xymatrix{A \ar@{>->}[r]^-{\alpha} &B \ar@{->>}[r]^-{\pi} &M}
\end{equation}
of monoids and monoid homomorphisms, where $\pi$ is surjective and $(A,\alpha)$ is a kernel of $\pi,$ such that for any $m\in M$ there exists an element $u_m\in B$ (called a \emph{representative} of $m$) satisfying the following factorization property: For any $x\in B$ such that $\pi(x)=m,$ one has $x=\alpha(a)+u_m$ for a unique $a\in A$ ($+$ denoting the monoid operation of $B$).

Observe that if $(A',\alpha')$ is another kernel of $\pi,$ then \eqref{eqn:Sext} is a Schreier extension if and only if
\[ \xymatrix{A' \ar@{>->}[r]^-{\alpha'} &B \ar@{->>}[r]^-{\pi} &M}\]
is a Schreier extension. For this reason, and to lighten the exposition, we shall often simply say that $\pi$ is a Schreier extension, if the above property holds.

When \eqref{eqn:Sext} is a Schreier extension, we denote by $R(\pi)$ the set of all representatives $u_m\in B.$ It is easy to see that, as a consequence of the uniqueness involved in the definition of a Schreier extension, if $u_m,v_m\in R(\pi)$ are two representatives of the same element $m\in M,$ one has $v_m=\alpha(a)+u_m$ for a unique \emph{invertible} element $a\in A$ and, conversely, $\alpha(a)+u_m\in R(\pi)$ for any $u_m\in R(\pi)$ and $a\in U(A)$ (here $U(A)$ denotes the subgroup of invertible elements of $A$). In particular, one has $R(\pi)=B$ if and only if $A$ is a group. \\

A morphism $(\alpha',\pi')\to(\alpha,\pi)$ of Schreier extensions is given by a commutative diagram
\begin{equation} \label{eqn:Smor}
\begin{aligned}
\xymatrix{A' \ar[d]_-{h} \ar@{>->}[r]^-{\alpha'} &B' \ar[d]_-{f} \ar@{->>}[r]^-{\pi'} &M' \ar[d]^-g \\
A \ar@{>->}[r]_-{\alpha} &B \ar@{->>}[r]_-{\pi} &M
}
\end{aligned}
\end{equation}
such that $f(u')\in R(\pi)$ for all $u\in R(\pi')$.

The following properties hold:
\begin{enumerate}
\item  If \eqref{eqn:Sext} is a Schreier extension, then $\pi$ is a cokernel of $\alpha$ (so that \eqref{eqn:Sext} is indeed a short exact sequence): see \cite[Section 4]{PatchkoriaII} or \cite[Proposition 2.6]{AMR} for a full proof.
\item If \eqref{eqn:Sext} is a Schreier extension and the monoid $A$ is (right) cancellative, for any $b\in B$ and $a,a'\in A$ the equality $\alpha(a)+b=\alpha(a')+b$ holds if and only if $a=a'$. Indeed, by writing $b=\alpha(a'')+u_{\pi(b)}$ with $u_{\pi(b)}\in R(\pi),$ we have $a+a''=a'+a''$ by the uniqueness involved in the definition of a Schreier extension, and hence $a=a'$ by the cancellativity of $A$.
\item The Short Five Lemma holds for Schreier extensions with morphisms \eqref{eqn:Smor}, meaning that if in a morphism \eqref{eqn:Smor} of Schreier extensions both $h$ and $g$ are monomorphisms (respectively, regular epimorphisms), then $f$ is also a monomorphism (respectively, a regular epimorphism): see \cite[Proposition 4.5]{PatchkoriaII} for a proof. In particular, $f$ is an isomorphism if so are $h$ and $g$.
\end{enumerate} \medskip

If \eqref{eqn:Sext} is a Schreier extension, $R(\pi)$ is only a subset of $B,$ in general. A special name, introduced in \cite{MMPS obstruction}, is used when $R(\pi)\subseteq B$ is a submonoid:

\begin{definition}
A Schreier extension \eqref{eqn:Sext} is \emph{regular} if $u+v\in R(\pi)$ for any $u, v\in R(\pi)$.
\end{definition}

One can prove that (regular) Schreier extensions are stable under pullbacks along arbitrary morphisms:

\begin{lemma} \label{lemma:stability_under_pullbacks}
If \eqref{eqn:Sext} is a Schreier extension and the square in the diagram
\[ \xymatrix{
&P \pullback \ar@{->>}[r]^-{\overline{\pi}} \ar[d]_-{\overline{g}} &{M'} \ar[d]^-{g} \\
A \ar@{>->}[r]_-{\alpha} &B \ar@{->>}[r]_-{\pi} &M} \]
is a pullback, then $\overline{\pi}$ is also a Schreier extension. Moreover, in this case, if $\pi$ is regular then $\overline{\pi}$ is also regular.
\end{lemma}

\begin{proof}
Indeed, if the above square is a pullback one can realize $P\cong B\times_M{M'}$ by $P=\{(b,m'):\pi(b)=g(m')\}$ (with projections $\overline{\pi}(b,m')=m'$ and $\overline{g}(b,m')=b$), and $\overline{\pi}$ is a Schreier extension with representatives $(u_{g(m')},m'),$ for any representative $u_{g(m')}\in R(\pi)$ of $g(m')$ for $\pi.$ Observe that, with this realization of $P,$ a kernel of $\overline{\pi}$ is given by $\overline{\alpha}=\la \alpha, 0\ra\colon A\rightarrow P,$ $\overline{\alpha}(a)=\big(\alpha(a),0\big).$ Then
\[
\xymatrix{
A \ar@{>->}[r]^-{\overline{\alpha}} \ar@{=}[d] &{P} \ar@{->>}[r]^-{\overline{\pi}} \ar[d]_-{\overline{g}} &{M'} \ar[d]^-{g} \\
A \ar@{>->}[r]_-{\alpha} &B \ar@{->>}[r]_-{\pi} &M}
\]
becomes a morphism of Schreier extensions. The fact that every representative of $\overline{\pi}$ is of the form $(u_{g(m')},m')$ with $u_{g(m')}\in R(\pi)$ also implies that the Schreier extension $\overline{\pi}$ is regular if so is $\pi$.
\end{proof}

When \eqref{eqn:Sext} is a Schreier extension and the kernel $A$ is commutative, one can easily prove that the map
\begin{equation}\label{eqn:induced_action} M\times A\longrightarrow A, \ (m,a)\longmapsto m\ast a\end{equation}
given by
\[ u_m+\alpha(a)=\alpha(m\ast a)+u_m \]
(where $u_m\in R(\pi)$ is any representative of $m$) is well defined and satisfies the following three properties ($0$ and $1$ denoting the neutral elements in $A$ and $M,$ respectively):
\begin{enumerate}
\item $1\ast a=a$ for all $a\in A$;
\item $m\ast 0=0$ for all $m\in M$;
\item $m\ast (a+a^\prime)=m\ast a+m\ast a^\prime$ for all $m\in M$ and $a,a^\prime\in A$.
\end{enumerate}
As a consequence, if \eqref{eqn:Sext} is a Schreier extension and $a\in U(A)$ is an invertible element of the kernel, for every $m\in M$ the element $m\ast a\in A$ is still invertible, its inverse being $-(m\ast a)=m\ast(-a).$ Further, one can prove that if $A$ is also cancellative, then the identity
\begin{itemize}
\item[(4)] $(m^\prime\cdot m)\ast a=m^\prime\ast(m\ast a)$
\end{itemize}
is also satisfied for all $m,m^\prime\in M$ and $a\in A.$ In this case, then, the map \eqref{eqn:induced_action} is a monoid action of $M$ on $A,$ which is equivalently described as a monoid homomorphism $\varphi\colon M\to\mathrm{End}(A),$ $\varphi(m)(a)=m\ast a,$ into the monoid of endomorphisms of $A.$ In particular, this means that the pair $(A,\varphi)$ is an $M$-semimodule. Observe that the cancellativity of $A$ is only a sufficient conditions for \eqref{eqn:induced_action} to be an action: for example, for any commutative monoid $A$ and any monoid $M$, the direct product gives rise to a Schreier extension
\[ \xymatrix{A \ar@{>->}[r]^-{\langle 1, 0 \rangle} & A \times M \ar@{->>}[r]^-{\pi_M} & M} \]
for which \eqref{eqn:induced_action} is the trivial action. See \cite{PatchkoriaII} or \cite[Section 3]{AMR} for more details. \\

Observe that if \eqref{eqn:Sext} is any Schreier extension (with kernel $A$ not necessarily commutative), for any representative $u_m\in B$ of an element $m\in M$ and any invertible element $a\in U(A)$, the unique $a'\in A$ such that $u_m+k(a)=k(a')+u_m$ is itself invertible in $A$: indeed, if $-a\in A$ is the inverse of $a$ and $a''\in A$ is the unique element such that $u_m+k(-a)=k(a'')+u_m$, we have
\begin{equation*}
\begin{split}
k(a''+a')+u_m&=k(a'')+k(a')+u_m\\
&=k(a'')+u_m+k(a)\\
&=u_m+k(-a)+k(a)\\
&=u_m+k(-a+a)\\
&=u_m\\
&=k(0)+u_m
\end{split}
\end{equation*}
and similarly
\begin{equation*}
\begin{split}
k(a'+a'')+u_m&=k(a')+k(a'')+u_m\\
&=k(a')+u_m+k(-a)\\
&=u_m+k(a)+k(-a)\\
&=u_m+k(a-a)\\
&=u_m\\
&=k(0)+u_m,
\end{split}
\end{equation*}
so that $a''+a'=0=a'+a''$. (In particular, when $A$ commutative and we consider the map \eqref{eqn:induced_action}, we have $-(m\ast a)=m\ast(-a)$ for every $m\in M$ and every $a\in U(A)$.)

We derive a useful tool for establishing the regularity of a Schreier extension:

\begin{lemma} \label{lemma:regular}
Consider a Schreier extension \eqref{eqn:Sext}. Let $m,m'\in M$ and suppose that $u_m,v_m\in R(\pi)$ are representatives of $m$, and $u_{m'},v_{m'}\in R(\pi)$ are representatives of $m'$. Then $v_m+v_{m'}\in R(\pi)$ if and only if $u_m+u_{m'}\in R(\pi)$.
\end{lemma}

\begin{proof}
Suppose that $u_m+u_{m'}\in R(\pi)$ (the other case is similar). Then
\begin{equation*}\begin{split}v_m+v_{m'}&=k(a)+u_m+k(a')+u_{m'}\\&=k(a)+k(a'')+u_m+u_{m'}\\&=k(a+a'')+u_m+u_{m'} \end{split}\end{equation*}
for two unique invertible elements $a,a'\in U(A)$, and a unique element $a''\in A$ which is likewise invertible (since so is $a''$) by what we observed above. The sum $a+a''$ is then itself invertible in $A$, and we conclude that $v_m+v_{m'}$ is a representative.
\end{proof}

We now recall from \cite{PatchkoriaII} a construction (also described in \cite{MMS push forward} in a special case), which is usually called the \emph{push forward construction} and which will play a crucial role in the rest of the paper. Given a Schreier extension  \eqref{eqn:Sext}, whose kernel $A$ is commutative and which induces an $M$-semimodule structure $\varphi \colon M \to \mathrm{End}(A)$ on $A$, and given a morphism $f \colon (A, \varphi) \to (A', \varphi')$ of $M$-semimodules, consider the semidirect product $A' \rtimes_{\varphi' \pi} B$ with respect to the action $\varphi' \pi \colon B \to \mathrm{End}(A')$. We build the diagram
\[ \xymatrix{ A \ar@{>->}[r]^{\alpha} \ar[dd]_f & B \ar@{->>}[r]^{\pi} \ar[d]_{\langle 0, 1 \rangle} & M \ar@{=}[dd] \\
& A' \rtimes_{\varphi' \pi} B \ar[d]^q & \\
A' \ar@{>->}[r]^{\alpha'} \ar[ur]^{\langle 1, 0 \rangle} & Q \ar@{->>}[r]^{\pi'} & M } \]
where $(Q, q)$ is a coequalizer of the pair of morphisms $\langle f, 0 \rangle, \ \langle 0, \alpha \rangle \colon A \to A' \rtimes_{\varphi' \pi} B$, $\alpha'$ is the composite $q \langle 1, 0 \rangle$, and $\pi'$ is induced by the universal property of the coequalizer, since
\[ \pi \pi_B \langle 0, \alpha \rangle = \pi \alpha = 0 = \pi \pi_B \langle f, 0 \rangle. \]
Explicitly, $Q$ can be described as the quotient of $A' \rtimes_{\varphi' \pi} B$ with respect to the congruence $\sim$ defined by
\[ (a'_1, b_1) \sim (a'_2, b_2) \quad \Leftrightarrow \quad \pi(b_1) = \pi(b_2) \ \text{and} \ a'_1 + f(a_1) = a'_2 + f(a_2), \]
where $a_i$ (for $i=1,2$) is the unique element of $A$ such that $b_i = \alpha(a_i) + u_{\beta(b_i)}$. Then $\pi'$ is given by $\pi'([(a', b)]) = \pi(b)$, where $[(a', b)]$ denotes the class of $(a', b)$ in the quotient.

It was shown in \cite{PatchkoriaII} that
\[ \xymatrix{ A' \ar@{>->}[r]^{\alpha'} & Q \ar@{->>}[r]^{\pi'} & M } \]
is a Schreier extension: for any $m \in M$, the equivalence class $[(0, u_m)]$ is a representative of $m$ (here $u_m$ is a representative of $m$ for the Schreier extension $\pi$).

The push forward has the following universal property, which was first proved in \cite{PatchkoriaII} in a particular case and later in \cite[Section 7]{AMR} in full generality: consider the diagram
\[ \xymatrix{ A \ar@{>->}[r]^{\alpha} \ar[d]_f & B \ar@/^1pc/[dd]^(.3){\zeta} \ar@{->>}[r]^{\pi} \ar[d]_{q \langle 0, 1 \rangle} & M \ar@{=}[d] \\
A' \ar@{>->}[r]^{\alpha'} \ar[d]_g & Q \ar@{->>}[r]^{\pi'} \ar@{.>}[d]_{g'} & M \ar@{=}[d] \\
A'' \ar@{>->}[r]_{\alpha''} & B'' \ar@{->>}[r]_{\pi''} & M } \]
where the lower row is a Schreier extension inducing an $M$-semimodule structure $\varphi'' \colon M \to \mathrm{End}(A'')$, $g \colon (A', \varphi') \to (A'', \varphi'')$ is a morphism of $M$-semimodules, and the triple $(gf, \zeta, id_M)$ is a morphism of Schreier extensions. Then there exists a unique morphism $g' \colon Q \to B''$ such that $g'q\langle 0,1\rangle=\zeta$ and $(g, g', id_M)$ is a morphism of Schreier extensions. We recall the definition of $g'$ for the convenience of the reader: first consider the morphism
\[ \tau \colon A' \rtimes_{\varphi' \pi} B \to B'' \]
given by $\tau(a', b) = \alpha'' g(a') + \zeta(b)$; it is a morphism of monoids, since
\begin{align*}
\tau((a'_1, b_1)+(a'_2, b_2)) &= \tau(a'_1 + \varphi' \pi(b_1)(a'_2), b_1 + b_2) \\
&= \alpha'' g(a'_1) + \alpha'' g(\varphi' \pi(b_1)(a'_2)) + \zeta(b_1) + \zeta(b_2) \\
&= \alpha'' g(a'_1) + \alpha''(\varphi'' \pi(b_1)(g(a'_2))) + \zeta(b_1) + \zeta(b_2) \\
&= \alpha'' g(a'_1) + \alpha''(\varphi'' \pi'' \zeta(b_1)(g(a'_2))) + \zeta(b_1) + \zeta(b_2) \\
&= \alpha'' g(a'_1) + \zeta(b_1) + \alpha'' g(a'_2) + \zeta(b_2) \\
&= \tau(a'_1, b_1) + \tau(a'_2, b_2)
\end{align*}
(using the equivariance of $g$ and the fact that the action $\varphi''$ is induced by the Schreier extension $\pi''$). Moreover, $\tau$ coequalizes $\langle 0, \alpha \rangle$ and $\langle f, 0 \rangle$, since
\[ \tau \langle 0, \alpha \rangle(a) = \tau(0, \alpha(a)) = \zeta \alpha(a) = \alpha'' gf(a) = \tau(f(a), 0) = \tau \langle f, 0 \rangle(a); \]
the universal property of the coequalizer then gives a unique morphism $g' \colon Q \to B''$ such that $g' q = \tau$. It is easy to check that $g'$ makes all the diagrams involved commutative, and it sends representatives to representatives, since $g'([(0, u_m)]) = \tau(0, u_m) = \zeta(u_m)$ is a representative for $\pi''$ by assumption.

Observe that if \eqref{eqn:Sext} is a regular Schreier extension, its push forward along any morphism of $M$-semimodules is regular, too, by Lemma \ref{lemma:regular} and the fact that $\{ [(0, u_m)] \, | \, m \in M \}$ is a set of representatives for the Schreier extension obtained as a push forward of \eqref{eqn:Sext}.

\begin{remark} \label{cocartesian lifting}
The universal property described above actually says that the push forward of a Schreier extension along a morphism of $M$-semimodules is cocartesian for the functor mapping a Schreier extension such that the map \eqref{eqn:induced_action} is an action to the induced $M$-semimodule structure on its kernel. See \cite{AMR} for more details.
\end{remark}

Now, let us denote by $\mathrm{SExt}(M, A, \varphi)$ the set of equivalence classes of Schreier extensions inducing the $M$-semimodule structure $\varphi$ on a commutative monoid $A,$ where two Schreier extensions are equivalent if there exists a morphism of Schreier extensions of the form
\[ \xymatrix{A \ar@{=}[d] \ar@{>->}[r]^-{\alpha'} & B' \ar[d]_-{f} \ar@{->>}[r]^-{\pi'} & M \ar@{=}[d] \\
A \ar@{>->}[r]_-{\alpha} & B \ar@{->>}[r]_-{\pi} & M
} \]
($f$ is then necessarily an isomorphism, by the Short Five Lemma). For any monoid $M$, we get a functor
\[ \mathrm{SExt}(M, -) \colon M\text{-}Semimod \to  Set \]
sending a morphism $f \colon (A, \varphi) \to (A', \varphi')$ of $M$-semimodules to the map associating with every Schreier extension inducing $\varphi$ its push forward along $f$. Using the universal properties of the push forward and of the pullback, it is straightforward to check that this functor preserves finite products. This allows us to use the following well-known, general result to equip every set $\mathrm{SExt}(M, A, \varphi)$ with a canonical commutative monoid structure:

\begin{theorem} \label{theo canonical monoid structure}
If $\mathcal{C}$ is a category with biproducts, every functor $F \colon \mathcal{C} \to  Set$ which preserves finite products factors through the category $CMon$ of commutative monoids.
\end{theorem}

The neutral element of the monoid $\mathrm{SExt}(M, A, \varphi)$ is the equivalence class of the split extension
\[ \xymatrix{A \ar@{>->}[r]^-{\langle 1,0 \rangle} &{A\rtimes_{\varphi}M} \ar@<.5ex>[r]^-{\pi_M} &M \ar@<.5ex>[l]^-{\langle 0,1\rangle}}\]
given by the semidirect product of $M$ and $A$ with respect to the action $\varphi.$ \\

We conclude this section with some auxiliary results that will be useful in the following. We start by recalling a general fact:

\begin{lemma} \label{lemma:general pointed cat}
Consider a commutative diagram
\[ \xymatrix{
{K'} \ar[r]^-{k'} \ar@{}[rd]|{(\ast)} \ar[d]_-{u} &{X'} \ar[r]^-{f'} \ar[d]_-v &{Y'} \ar@{>->}[d]^-w \\
{K} \ar[r]_-{k} &{X} \ar[r]_-f &{Y}
}\]
in a pointed category $\mathcal{C},$ where $w$ is a monomorphism. Then:
\begin{enumerate}
\item If the square $(\ast)$ is a pullback and $k$ is a kernel of $f,$ the morphism $k'$ is a kernel of $f';$
\item If $k$ is a monomorphism and $k'$ is a kernel of $f'$, the square $(\ast)$ is a pullback.
\end{enumerate}
\end{lemma}

In the category of monoids, we also have:

\begin{lemma} \label{lemma:right_square_pullback}
Given a morphism
\begin{equation} \label{eqn:lemma1}
\begin{aligned}
\xymatrix{A \ar@{=}[d] \ar@{>->}[r]^-{\alpha'} &B' \ar@{}[rd]|-{(\ast\ast)}\ar[d]_-{f} \ar@{->>}[r]^-{\pi'} &M' \ar[d]^-g \\
A \ar@{>->}[r]_-{\alpha} &B \ar@{->>}[r]_-{\pi} &M
}
\end{aligned}
\end{equation}
of Schreier extensions, the square $(\ast\ast)$ is a pullback.
\end{lemma}

\begin{proof}
Consider the factorization
\[
\xymatrixrowsep{2.5pc}
\xymatrixcolsep{2.5pc}
\xymatrix{
A \ar@{=}[d] \ar@{>->}[r]^-{\alpha'} &B' \ar[d]_-{\la f,\pi' \ra} \ar@{->>}[r]^-{\pi'} &M'  \ar@{=}[d] \\
A \ar@{=}[d] \ar@{>->}[r]^-{\overline{\alpha}} &P \pullback \ar[d]_-{\overline{g}} \ar@{->>}[r]^-{\overline{\pi}} &M' \ar[d]^-g \\
A \ar@{>->}[r]_-{\alpha} &B \ar@{->>}[r]_-{\pi} &M
}
\]
of $(\ast\ast)$ through a pullback $P\cong B\times_{M}M'.$ Since the morphism $f$ in \eqref{eqn:lemma1} preserves the representatives, so does $\la f,\pi'\ra.$ By the Short Five Lemma, we conclude that $\la f,\pi'\ra$ is an isomorphism.
\end{proof}

\begin{lemma} \label{lemma:composition_of_Schreier}
Consider the following commutative diagram in $\mathbf{Mon}$
\begin{equation}\label{eqn:middle_3x3}
\begin{aligned}
\xymatrix{
H \ar@{>->}[d]_-{l} \ar@{=}[r] &H \ar@{>->}[d]_-{r} \ar[r] &0 \ar[d] \\
X \ar@{>->}[r]^-{\sigma} \ar@{}[rd]|{(\ast\ast\ast)} \ar@{->>}[d]_-{f} &Y \ar@{->>}[d]_-{g} \ar@{->>}[r]^-{\varphi} &C \ar@{=}[d] \\
A \ar@{>->}[r]_-{\alpha} &B \ar@{->>}[r]_-{\beta} &C,
}
\end{aligned}
\end{equation}
in which $(r,g),$ $(\alpha,\beta)$ are Schreier extensions and $(X,\sigma)$ is a kernel of $\varphi.$ (In this situation, the square $(\ast\ast\ast)$ is necessarily a pullback by Lemma \ref{lemma:general pointed cat} so that by Lemma \ref{lemma:stability_under_pullbacks} the pair $(l,f)$ is also a Schreier extension and the triple $(1_H,\sigma,\alpha)$ is a morphism of Schreier extensions.) Suppose moreover that the Schreier extension $(r,g)$ is regular. Then the pair $(\sigma, \varphi=\beta g)$ is also a Schreier extension, and $(f,g,1_C)$ is a morphism of Schreier extensions.
\end{lemma}

\begin{proof}
Let $c\in C$ and consider a representative $v_c\in B$ of $c$ for $\beta.$ Then, if $y\in Y$ is such that $\varphi(y)=\beta\big(g(y)\big)=c,$ there is a unique $a\in A$ such that \begin{equation}\label{eqn:dec_g}g(y)=\alpha(a)+v_c.\end{equation} Let $u_a\in X$ be a representative of $a$ for $f$: then in particular $f(u_a)=a,$ so that \[ g(y)=\alpha\big(f(u_a)\big)+v_c=g\big(\sigma(u_a)\big)+v_c. \] Moreover, if $u'_{g(y)}\in Y$ is a representative of $g(y)$ for $g,$ we have a decomposition \[ y=r(h)+u'_{g(y)}=\sigma\big(l(h)\big)+u'_{g(y)} \] for a unique $h\in H$: thus
\begin{equation*}
\begin{split}
g(u'_{g(y)})=g(y)&=g\big(\sigma(u_a)\big)+v_c\\
&=g\big(\sigma(u_a)\big)+g(u'_{v_c})\\
&=g\big(\sigma(u_a)+u'_{v_c}\big)
\end{split}
\end{equation*}
for some representative $u'_{v_c}\in Y$ of $v_c\in B$ for $g.$ Since by assumption the Schreier extension $(r,g)$ is regular and the three elements $u'_{g(y)},$ $u'_{v_c},$ $\sigma(u_a)$ are representatives for $g$ (using the fact that $u_a$ is a representative for $f$ and $(1_H,\sigma,\alpha)$ is a morphism of Schreier extensions), it follows that there exists a unique (invertible) element $h'\in U(H)$ such that
\[ u'_{g(y)}=r(h')+\big(\sigma(u_a)+u'_{v_c}\big)=\sigma\big(l(h')+u_a\big)+u'_{v_c}, \]
resulting in a decomposition
\begin{equation*}
\begin{split}
y&=\sigma\big(l(h)\big)+u'_{g(y)}\\
&=\sigma\big(l(h)\big)+\sigma\big(l(h')+u_a\big)+u'_{v_c}\\
&=\sigma\big(l(h+h')+u_a\big)+u'_{v_c}.
\end{split}
\end{equation*}
We are left to prove the uniqueness of this decomposition with respect to $u'_{v_c}.$ If $y=\sigma(x)+u'_{v_c}$ for some other $x\in X,$ we have (with respect to the decomposition \eqref{eqn:dec_g}) \[ \alpha(a)+v_c=g(y)=g\big(\sigma(x)+u'_{v_c}\big)=g\big(\sigma(x)\big)+v_c=\alpha\big(f(x)\big)+v_c,\]
so that $f(x)=a$ (since $v_c$ is a representative for $f$). Then \begin{equation}\label{eqn:dec_x} x=l(\overline{h})+u_a \end{equation} for a unique $\overline{h}\in H,$ and we have to prove that $\overline{h}=h+h'.$ Indeed, by \eqref{eqn:dec_x} we have two decompositions
\[ y=\sigma(x)+u'_{v_c}=\sigma\big(l(\overline{h}+u_a)\big)+u'_{v_c}=r(\overline{h})+\big(\sigma(u_a)+u'_{v_c}\big)\]
and
\[ y=\sigma\big(l(h+h')+u_a\big)+u'_{v_c}=r(h+h')+\big(\sigma(u_a)+u'_{v_c}\big) \]
of the same element with respect to a representative of $g$ (again, using the regularity of $g$), which by uniqueness entails the desired equality $\overline{h}=h+h'.$

Finally, since $g(u'_{v_c})=v_c$ is a representative of $\beta$ by construction, it follows that $(f,g,1_C)$ is a morphism of Schreier extensions.
\end{proof}

\begin{corollary} \label{cor:comp_of_reg_Schreier_is_reg_Schreier}
In the situation of Lemma \ref{lemma:composition_of_Schreier}, if in diagram \eqref{eqn:middle_3x3} both Schreier extensions $g$ and $\beta$ are regular, their composition $\varphi=\beta g$ is also regular.
\end{corollary}

\begin{proof}
Let $c,c'\in C$ and consider representatives $u'_{v_c}, u'_{v_{c'}}\in Y$ for $\varphi$ of $c$ and $c'$, respectively, as in the proof of Lemma \ref{lemma:composition_of_Schreier}. Then, since the Schreier extension $g$ is regular, $u'_{v_c}+ u'_{v_{c'}}\in Y$ is a representative of \[g(u'_{v_c}+ u'_{v_{c'}})=g(u'_{v_c})+g(u'_{v_{c'}})=v_c+v_{c'}\] for $g$, and $v_c+v_{c'}$ is a representative of $c\cdot c'\in C$ for $\beta$ since by assumption the latter is also a regular Schreier extension. Again as in the proof of Lemma \ref{lemma:composition_of_Schreier}, $u'_{v_c}+ u'_{v_{c'}}$ is then a representative of $c\cdot c'$ for $\beta g=\varphi$, and by Lemma \ref{lemma:regular} we conclude that $\varphi$ is a regular Schreier extension.
\end{proof}

\section{Crossed Schreier extensions} \label{section crossed Schreier extensions}
We recall from \cite{JS} the following notion, which is the generalization to monoids of the classical one of crossed module of groups:

\begin{definition} \label{def:crossed_semimodule}
A \emph{crossed semimodule} is a pair $(B\xlongrightarrow{\delta} C, \psi)$ where $B$ and $C$ are monoids, $\delta$ is a monoid homomorphism and $\psi \colon C \to \mathrm{End}(B),$ $\psi(c)(b)=c*_{\psi}b,$ is a monoid action of $C$ on $B$, satisfying the following conditions:
\begin{enumerate}
\item $\delta(c *_{\psi} b) + c = c + \delta(b)$ \ for all $b\in B,$ $c\in C$;
\item $\delta(b_1) *_{\psi} b_2 + b_1 = b_1 + b_2$ \ for all $b_1,b_2\in B$,
\end{enumerate}
where we use the additive notation for the monoid operations on $B$ and $C$, though neither are assumed to be commutative.

A morphism of crossed semimodules between $(B\xlongrightarrow{\delta} C, \psi)$ and $(B'\xlongrightarrow{\delta'} C', \psi')$ is a pair of monoid homomorphisms $g \colon B \to B'$, $h \colon C \to C'$ such that the square
\[ \xymatrix{ B \ar[d]_g \ar[r]^{\delta} & C \ar[d]^h \\
B' \ar[r]_{\delta'} & C' } \]
commutes and which are equivariant with respect to the actions, meaning that for all $b \in B$, $c \in C$
\[ g(c *_{\psi} b) = h(c) *_{\psi'} g(b). \]
\end{definition}

Consider now the diagram

\begin{equation}\label{crossed sequence}
\xymatrix{ A \ar@{>->}[r]^{\alpha} & B \ar[rr]^{\delta} \ar@{->>}[dr]_{\beta} & & C \ar@{->>}[r]^{\pi} & M, \\
& & N \ar@{>->}[ur]_{\gamma} & & }
\end{equation}
where $(B\xlongrightarrow{\delta} C, \psi)$ is a crossed semimodule, $(\beta, \gamma)$ is the image factorization of $\delta$, $(A, \alpha)$ is the kernel of $\delta$, and $(M, \pi)$ is the cokernel of $\delta$. The monoid $M$ can then be realized as the quotient of $C$ with respect to the congruence $\equiv$ generated by the equalities $\delta(b) = 0$ for all $b \in B$. Explicitly, two elements $c, c' \in C$ are equivalent with respect to $\equiv$ if and only if there exist elements $c_1, \ldots, c_n \in C$ and $b_1, \ldots, b_{n+1}, b'_1, \ldots b'_{n+1} \in B$ such that

\begin{align*}
  c & = \delta(b_1)+ c_1 + \ldots + \delta(b_n) + c_n + \delta(b_{n+1}) \\
  c' & = \delta(b'_1)+ c_1 + \ldots + \delta(b'_n) + c_n + \delta(b'_{n+1}).
\end{align*}

In such a situation, the kernel $A$ is necessarily contained in the center $Z(B)$ of $B,$ since for all $a\in A$ and $b \in B$ one has
\[ \alpha(a)+b=\delta\big(\alpha(a)\big)*_{\psi}b+\alpha(a)=0*_{\psi}b+\alpha(a)=b+\alpha(a) \]
(using the second crossed semimodule axiom). In particular, $A$ is a commutative monoid. In the case of groups, $\psi$ would always induce an action of $M$ on $A$, but this is not the case for monoids, in general: we now consider some additional conditions on \eqref{crossed sequence} to guarantee the existence of such induced action.

\begin{definition}
We say that \eqref{crossed sequence} is a \emph{crossed Schreier extension} if the sequences
\[ \xymatrix{ A \ar@{>->}[r]^{\alpha} & B \ar@{->>}[r]^{\beta} & N} \quad \text{and} \quad \xymatrix{ N \ar@{>->}[r]^{\gamma} & C \ar@{->>}[r]^{\pi} & M} \]
are Schreier extensions, and both $A$ and $N$ are (right) cancellative monoids.
\end{definition}

Observe that, in the above situation, the cancellativity of $A$ and $N$ implies that $B$ is also (right) cancellative. Indeed, let $b_1,b_2,b_3\in B$ be such that $b_1+b_3=b_2+b_3$. Then $\beta(b_1)=\beta(b_2)$, because $\beta(b_1)+\beta(b_3)=\beta(b_2)+\beta(b_3)$ and $N$ is cancellative. This means that we can write $b_1=\alpha(a)+u$ and $b_2=\alpha(a_2)+u$ by means of the same representative $u\in R(\beta)$. Further, as we already mentioned, the fact that in the Schreier extension $\beta$ the kernel $A$ is cancellative guarantees that any equality $\alpha(a)+b=\alpha(\widetilde{a})+b$ with $a,\widetilde{a}\in A$ and $b\in B$ implies that $a=\widetilde{a}$. Thus, by $\alpha(a_1)+(u+b_3)=\alpha(a_2)+(u+b_3)$ we conclude that $a_1=a_2$, so that $b_1=b_2$. \\

Given a crossed Schreier extension \eqref{crossed sequence}, we start by showing that the action $\psi$ of $C$ on $B$ restricts to an action on $A$. Indeed, if $a \in A$ and $c \in C$, then
\[ \delta\big(c *_{\psi} \alpha(a)\big) + c = c + \delta\big(\alpha(a)\big) = c. \]
Being $\pi$ a Schreier extension (with representatives $u_m$ for $m \in M$), we have that there exists a unique $n \in N$ such that $c = \gamma(n) + u_m$, where $m = \pi(c)$. Hence
\[ \delta\big(c *_{\psi} \alpha(a)\big) + c = \delta\big(c *_{\psi} \alpha(a)\big) + \gamma(n) + u_m = \gamma(n) + u_m = c \]
and, thanks to the uniqueness in the Schreier condition, we get \[\delta\big(c *_{\psi} \alpha(a)\big) + \gamma(n) = \gamma(n).\] Being $N$ right cancellative, we obtain $\delta\big(c *_{\psi} \alpha(a)\big) = 0$, whence $c *_{\psi} \alpha(a) \in \mathrm{Ker}(\delta)$ and we can write $c*_{\psi}a\in A.$ \\

Next we show that this action of $C$ on $A$ induces an action of $M$ on $A$. Let $c_1, c_2 \in C$ be such that $\pi(c_1) = \pi(c_2) = m$. Then there exist unique $n_1, n_2 \in N$ such that $c_i = \gamma(n_i) + u_m$, $i = 1,2$. Let $b_1, b_2 \in B$ be such that $\beta(b_i) = n_i,$ so that $c_i = \delta(b_i) + u_m$. Given $a \in A$, one has
\[ c_i *_{\psi} a = (\delta(b_i) + u_m) *_{\psi} a = \delta(b_i) *_{\psi} (u_m *_{\psi} a) \]
and, by the crossed semimodule assumption,
\[ \alpha(\delta(b_i) *_{\psi} (u_m *_{\psi} a)) + b_i = b_i + \alpha(u_m *_{\psi} a) = \alpha(u_m *_{\psi} a) + b_i, \]
where the second equality holds since $A$ is contained in the center of $B$. Being $\beta$ a Schreier extension, there exist unique $a_1, a_2 \in A$ such that $b_i = \alpha(a_i) + u_{n_i}$, $i = 1,2$. Then we get
\[ \delta(b_i) *_{\psi} (u_m *_{\psi} a) + a_i = (u_m *_{\psi} a) + a_i,\]
and by the cancellativity of $A$ we obtain
\[ \delta(b_1) *_{\psi} (u_m *_{\psi} a) = u_m *_{\psi} a = \delta(b_2) *_{\psi} (u_m *_{\psi} a), \]
and hence $c_1 *_{\psi} a = c_2 *_{\psi} a.$ This gives an induced action $\varphi \colon M \to \mathrm{End}(A).$

\begin{definition} \label{def morphism crossed Schreier ext}
A morphism of crossed Schreier extensions is a commutative diagram
\[ \xymatrix{ A \ar@{>->}[r]^{\alpha} \ar[dd]_f & B \ar[rr]^{\delta} \ar@{->>}[dr]_{\beta} \ar[dd]_g & & C \ar@{->>}[r]^{\pi} \ar[dd]^h & M \ar[dd]^l \\
& & N \ar@{>->}[ur]_{\gamma} \ar[dd]^(.3)n & & \\
A' \ar@{>->}[r]^{\alpha'} & B' \ar[rr]^(.3){\delta'} \ar@{->>}[dr]_{\beta'} & & C' \ar@{->>}[r]^{\pi'} & M' \\
& & N' \ar@{>->}[ur]_{\gamma} & & } \]
where $(g, h)$ is a morphism of crossed semimodules and the triples $(f, g, n)$ and $(n, h, l)$ are morphisms of Schreier extensions.
\end{definition}

We say that two crossed Schreier extensions are equivalent if they induce the same action of $M$ on $A$ and they are connected by a zigzag of morphisms of crossed Schreier extensions of the form
\[ \xymatrix{ A \ar@{>->}[r]^{\alpha} \ar@{=}[dd] & B \ar[rr]^{\delta} \ar@{->>}[dr]_{\beta} \ar[dd]_g & & C \ar@{->>}[r]^{\pi} \ar[dd]^h & M \ar@{=}[dd] \\
& & N \ar@{>->}[ur]_{\gamma} \ar[dd]^(.3)n & & \\
A \ar@{>->}[r]^{\alpha'} & B' \ar[rr]^(.3){\delta'} \ar@{->>}[dr]_{\beta'} & & C' \ar@{->>}[r]^{\pi'} & M'. \\
& & N' \ar@{>->}[ur]_{\gamma} & & } \]

Let us denote by $\mathrm{SExt}^2(M, A, \varphi)$ the set of equivalence classes of crossed Schreier extensions inducing the $M$-semimodule structure $\varphi \colon M \to \mathrm{End}(A)$. Again, we want to use Theorem \ref{theo canonical monoid structure} to equip $\mathrm{SExt}^2(M, A, \varphi)$ with a canonical commutative monoid structure. To do that, we need to extend to crossed Schreier extensions the pullback and the push forward construtions considered in the previous section.

\subsection{Pullback of crossed Schreier extensions}
Given a crossed Schreier extension \eqref{crossed sequence} and a morphism of monoids $f \colon M' \to M$, let us consider the commutative diagram
\[ \xymatrix{ A \ar@{>->}[r]^{\alpha} \ar@{=}[dd] & B \ar[rr]^{\delta'} \ar@{->>}[dr]_{\beta} \ar@{=}[dd] & & C' \pullback \ar@{->>}[r]^{\pi'} \ar[dd]^g & M' \ar[dd]^f \\
& & N \ar@{>->}[ur]_{\gamma'} \ar@{=}[dd] & & \\
A \ar@{>->}[r]^{\alpha} & B \ar[rr]^(.3){\delta} \ar@{->>}[dr]_{\beta} & & C \ar@{->>}[r]^{\pi} & M, \\
& & N \ar@{>->}[ur]_{\gamma} & & } \]
where the right hand side square is a pullback (and so $C'$ is, up to isomorphisms, the monoid of pairs $(c, m')$ where $c \in C$ and $m' \in M'$ are such that $\pi(c) = f(m')$), and $\delta' = \langle \delta, 0 \rangle,$ $\gamma' = \langle \gamma, 0 \rangle$ are induced by the universal property of the pullback. Thanks to Lemma \ref{lemma:stability_under_pullbacks}, the sequence $\xymatrix{ N \ar[r]^{\gamma'} & C' \ar[r]^{\pi'} & M' }$ is a Schreier extension. We want to show that there is an induced action $\psi'$ of $C'$ on $B$ which turns the upper row into a crossed Schreier extension and the whole diagram into a morphism of crossed Schreier extensions. Indeed, it is enough to define $\psi'=\psi g,$ where $\psi\colon C\to\mathrm{End}(B)$ is the action associated with the lower crossed Schreier extension, so that $(c, m') *_{\psi'} b = c *_\psi b.$ The pair $(\delta', \psi')$ is a crossed semimodule, since for all $c \in C, m' \in M'$ and $b, b_1, b_2 \in B$ one has
\[ \delta'((c, m') *_{\psi'} b) + (c, m') = \delta'(c *_{\psi} b) + (c, m') = (\delta(c *_{\psi} b), 0) + (c, m') = \]
\[ = (\delta(c *_{\psi} b) + c, m') = (c + \delta(b), m') = (c, m') + (\delta(b), 0) = (c, m') + \delta'(b) \] and
\[ \delta'(b_1) *_{\psi'} b_2 + b_1 = (\delta(b_1), 0) *_{\psi'} b_2 + b_1 = \delta(b_1) *_{\psi} b_2 + b_1 = b_1 + b_2. \]
The fact that $(1_B, g)$ gives a morphism of crossed semimodules is obvious.

Let us now discuss the universal property of this construction: Consider the following diagram
\[ \xymatrix{ A \ar@{>->}[r]^{\alpha''} \ar@{=}[dd] & B'' \ar[rr]^{\delta''} \ar@{->>}[dr]_{\beta''} \ar[dd]_{h'} & & C'' \ar@{->>}[r]^{\pi''} \ar@{.>}[dd]^{g''} \ar@/^2pc/[dddd]^(.3){g'} & M'' \ar[dd]^{f''} \ar@/^2pc/[dddd]^{f'} \\
& & N'' \ar@{>->}[ur]_{\gamma''} \ar@{.>}[dd]_(.3)k & & \\
A \ar@{>->}[r]^{\alpha} \ar@{=}[dd] & B \ar[rr]^(.3){\delta'} \ar@{->>}[dr]_{\beta} \ar@{=}[dd] & & C' \ar@{->>}[r]^(.4){\pi'} \ar[dd]^g & M' \ar[dd]^f \\
& & N \ar@{>->}[ur]_{\gamma'} \ar@{=}[dd] & & \\
A \ar@{>->}[r]^{\alpha} & B \ar[rr]^(.3){\delta} \ar@{->>}[dr]_{\beta} & & C \ar@{->>}[r]^{\pi} & M, \\
& & N \ar@{>->}[ur]_{\gamma} & & } \]
where $C'$ is the pullback of $\pi$ along $f$, $f' = f  f''$, and the $4$-tuple $(1_A, h', g', f')$ is a morphism of crossed Schreier extensions. The universal property of the pullback gives a unique morphism $g'' \colon C'' \to C'$ such that $g' = g g''$ and $\pi' g'' = f'' \pi''$. The universal property of the kernel induces then the unique morphism $k \colon N'' \to N$ completing the above into a commutative diagram.

The morphism $g''$ sends representatives to representatives: indeed, given a representative $u_z \in R(\pi'')$ for $z \in M''$, $g''(u_z) = (g'(u_z), f''(z))$ is a representative thanks to the description of the representatives of $\pi'$ given in the proof of Lemma \ref{lemma:stability_under_pullbacks}. To prove that $(h', g'')$ is a morphism of crossed semimodules, observe that for any $c'' \in C''$ and any $b'' \in B''$ we have
\[ g''(c'') *_{\psi'} h'(b'') = (g'(c''), f'' \pi''(c'')) *_{\psi'} h'(b'') = g'(c'') *_{\psi} h'(b') = h'(c'' *_{\psi''} b''), \]
where the last equality holds since $(h', g')$ is a morphism of crossed semimodules.

\subsection{Push forward of crossed Schreier extensions}
Given a crossed Schreier extension \eqref{crossed sequence} and a morphism of cancellative $M$-semimodules $f \colon (A,\varphi)\to (A',\varphi')$, let us consider the following commutative diagram:
\[ \xymatrix{ A \ar@{>->}[r]^{\alpha} \ar[dd]_f & B \ar[rr]^{\delta} \ar@{->>}[dr]_{\beta} \ar[d]_{\langle 0, 1 \rangle} & & C \ar@{->>}[r]^{\pi} \ar@{=}[dd] & M \ar@{=}[dd] \\
& A' \times B \ar[d]^q & N \ar@{>->}[ur]_{\gamma} \ar@{=}[dd] & & \\
A' \ar@{>->}[r]^{\alpha'} \ar[ur]^{\langle 1, 0 \rangle} & Q \ar[rr]^(.3){\delta'} \ar@{->>}[dr]_{\beta'} & & C \ar@{->>}[r]^{\pi} & M \\
& & N \ar@{>->}[ur]_{\gamma} & & } \]
where $(Q, q)$ is the coequalizer of the morphisms $\langle f, 0 \rangle, \ \langle 0, \alpha \rangle \colon A \to A' \times B$, $\alpha'$ is the composite $q \langle 1, 0 \rangle$ and $\delta'$ is induced by the universal property of the coequalizer, since
\[ \delta \pi_B \langle 0, \alpha \rangle = \delta \alpha = 0 = \delta \pi_B \langle f, 0 \rangle. \]
Explicitly, $Q$ can be described as the quotient of $A' \times B$ with respect to the congruence $\sim$ defined by
\[ (a'_1, b_1) \sim (a'_2, b_2) \quad \Leftrightarrow \quad \beta(b_1) = \beta(b_2) \ \text{and} \ a'_1 + f(a_1) = a'_2 + f(a_2), \]
where $a_i$, $i=1,2$ is the unique element of $A$ such that $b_i = \alpha(a_i) + u_{\beta(b_i)}$. Then $\delta'$ is given by $\delta'([(a', b)]) = \delta(b)$; in the same way, $\beta'$ can be seen as induced by the universal property of the coequalizer. The construction is essentially the same we described in the previous section for Schreier extensions of semimodules, the only difference being that the action of $B$ on $A'$ is now trivial. As a consequence, we get that $(\alpha', \beta')$ is a Schreier extension. \\

We define an action $\psi' \colon C \to \mathrm{End}(Q)$ by putting
\[ c *_{\psi'} [(a', b)] = [(\pi(c) *_{\varphi'} a', c *_{\psi} b)]. \]
We have to check that $\psi'$ is well defined. If $(a'_1, b_1) \sim (a'_2, b_2)$, then
\[ \beta(b_1) = \beta(b_2) \ \text{and} \ a'_1 + f(a_1) = a'_2 + f(a_2), \]
where $b_i = \alpha(a_i) + u_{\beta(b_i)},$ and we want to show that
\[ (\pi(c) *_{\varphi'} a'_1, c *_{\psi} b_1) \sim (\pi(c) *_{\varphi'} a'_2, c *_{\psi} b_2), \]
i.e. that
\[ \beta(c *_{\psi} b_1) = \beta(c *_{\psi} b_2) \ \text{and} \ \pi(c) *_{\varphi'} a'_1 + f(\bar{a}_1) = \pi(c) *_{\varphi'} a'_1 + f(\bar{a}_2), \]
where $\bar{a}_i$ (for $i=1,2$) is the unique element of $A$ such that $c *_{\psi} b_i = \alpha(\bar{a}_i) + u_{\beta(c \cdot_{\psi} b_i)}$. By assumption, we have that
\[ \delta(c *_{\psi} b_1) + c = c + \delta(b_1) = c + \delta(b_2) = \delta(c *_{\psi} b_2) + c, \]
and if $m = \pi(c)$ then there exists a unique $n \in N$ such that $c = \gamma(n) + u_m$; hence
\[ \gamma \beta(c *_{\psi} b_1) + \gamma(n) + u_m = \gamma \beta(c *_{\psi} b_2) + \gamma(n) + u_m. \]
By the uniqueness in the Schreier condition, we get $\beta(c *_{\psi} b_1) + n = \beta(c *_{\psi} b_2) + n,$ and thus $\beta(c *_{\psi} b_1) = \beta(c *_{\psi} b_2)$ since $N$ is right cancellative. To prove the second equality, first observe that by applying the action of $\pi(c)$ to the identity $a'_1 + f(a_1) = a'_2 + f(a_2)$ we get
\[ \pi(c) *_{\varphi'} a'_1 + \pi(c) *_{\varphi'} f(a_1) = \pi(c) *_{\varphi'} (a'_1 + f(a_1)) = \]
\[ = \pi(c) *_{\varphi'} (a'_2 + f(a_2)) = \pi(c) *_{\varphi'} a'_2 + \pi(c) *_{\varphi'} f(a_2), \]
i.e.
\begin{equation} \label{equality from equivariance}
\pi(c) *_{\varphi'} a'_1 + f(\pi(c) *_{\psi} a_1) = \pi(c) *_{\varphi'} a'_2 + f(\pi(c) *_{\psi} a_2),
\end{equation}
using the equivariance of $f.$ Moreover, if $\tilde{a}_i \in A,$ $i = 1, 2,$ is such that $c *_{\psi} u_{\beta(b_i)} = \alpha(\tilde{a}_i) + u_{\beta(c *_{\psi} b_i)}$, by $\beta(b_1) = \beta(b_2)$ and $\beta(c *_{\psi} b_1) = \beta(c *_{\psi} b_2)$ we get $\tilde{a}_1 = \tilde{a}_2$. Let us call $\tilde{a}$ such element. Now, on one hand one has
\[ c *_{\psi} b_i = \alpha(\bar{a}_i) + u_{\beta(c *_{\psi} b_i)}, \]
and, on the other hand,
\[ c *_{\psi} b_i = c *_{\psi} (\alpha(a_i) + u_{\beta(b_i)}) = c *_{\psi} \alpha(a_i) + c *_{\psi} u_{\beta(b_i)} = \alpha(\pi(c) *_{\psi} a_i) + \alpha(\tilde{a}) + u_{\beta(c *_{\psi} b_i)}, \]
so that $\bar{a}_i = \pi(c) *_{\psi} a_i + \tilde{a}$. Hence
\[ \pi(c) *_{\varphi'} a'_1 + f(\bar{a}_1) = \pi(c) *_{\varphi'} a'_1 + f(\pi(c) *_{\psi} a_1) + f(\tilde{a}) = \]
\[ = \pi(c) *_{\varphi'} a'_2 + f(\pi(c) *_{\psi} a_2) + f(\tilde{a}) = \pi(c) *_{\varphi'} a'_2 + f(\bar{a}_2), \]
where the second equality is \eqref{equality from equivariance}. \\

The pair $(\delta', \psi')$ is a crossed semimodule: indeed,
\[ \delta'(c *_{\psi'} [(a', b)]) + c = \delta'([(\pi(c) *_{\varphi'} a', c *_{\psi} b)]) + c = \delta(c *_{\psi} b)+c = c + \delta(b) = c + \delta'([(a', b)]) \]
and
\[ \delta'([(a'_1, b_1)]) *_{\psi'} [(a'_2, b_2)] + [(a'_1, b_1)] = \delta(b_1) *_{\psi'} [(a'_2, b_2)] + [(a'_1, b_1)] = \]
\[ = [(\pi \delta(b_1) *_{\varphi'} a'_2, \delta(b_1) *_{\psi} b_2)] + [(a'_1, b_1)] = [(a'_2, \delta(b_1) *_{\psi} b_2)] + [(a'_1, b_1)] = \]
\[ = [(a'_2 + a'_1, \delta(b_1) *_{\psi} b_2 + b_1)] = [(a'_1 + a'_2, b_1 + b_2)] = [(a'_1, b_1)] + [(a'_2, b_2)]. \]
Further, the sequence $(\alpha', \beta')$ is a Schreier extension. In fact, if $n \in N$ and $u_n\in R(\beta),$ define $u'_n = [(0, u_n)]$. This gives representatives for $(\alpha', \beta'),$ since any $[(a', b)] \in Q$ can be decomposed as
\[ [(a', b)] = [(a', \alpha(a) + u_{\beta(b)})] = [(0, \alpha(a))] + [(a', u_{\beta(b)})] = [(f(a), 0)] + [(a', u_{\beta(b)})] = \]
\[ = [(f(a) + a', 0)] + [(0, u_{\beta(b)})] = \alpha'(f(a)+a') + u'_{\beta(b)}, \]
and if $[(a', b)] = \alpha'(a'_1) + u'_{\beta(b)} = \alpha'(a'_2) + u'_{\beta(b)}$ then $[(a'_1, u_{\beta(b)})] = [(a'_2, u_{\beta(b)})],$ so that $a'_1 = a'_2$ by the definition of the congruence $\sim.$ It is immediate to check that $(q \langle 0, 1 \rangle, 1_C)$ is a morphism of crossed semimodules. \\

Moreover, the push forward construction is universal. Indeed, consider the diagram
\[ \xymatrix{ A \ar@{>->}[r]^{\alpha} \ar[dd]_f & B \ar@/^2pc/[dddd]^(.3){\zeta} \ar[rr]^{\delta} \ar@{->>}[dr]_{\beta} \ar[d]_{\langle 0, 1 \rangle} & & C \ar@{->>}[r]^{\pi} \ar@{=}[dd] \ar@/^2pc/[dddd]^(.3){v} & M \ar@{=}[dd] \\
& A' \times B \ar[d]_q & N \ar@{>->}[ur]_{\gamma} \ar@{=}[dd] & & \\
A' \ar@{>->}[r]^{\alpha'} \ar[ur]^{\langle 1, 0 \rangle} \ar[dd]_g & Q \ar[rr]^(.4){\delta'} \ar@{->>}[dr]_(.4){\beta'} \ar@{.>}[dd]_{\zeta'} & & C \ar@{->>}[r]^(.4){\pi} \ar[dd]^v & M \ar@{=}[dd] \\
& & N \ar@{>->}[ur]_{\gamma} \ar@{.>}[dd]^(.3)k & & \\
A'' \ar@{>->}[r]^{\alpha''} & B'' \ar[rr]^(.3){\delta''} \ar@{->>}[dr]_{\beta''} & & C'' \ar@{->>}[r]^{\pi''} & M, \\
& & N'' \ar@{>->}[ur]_{\gamma''} & & } \]
where $g\colon(A',\varphi')\to(A'',\varphi'')$ is a morphism of $M$-semimodules ($\varphi'' \colon M \to \mathrm{End}(A'')$ denoting the induced action of $M$ on $A''$), $(gf, \zeta, v, 1_M)$ is a morphism of crossed Schreier extensions, and $k \colon N \to N''$ is the induced morphism turning $(k, v, 1_M)$ a morphism of Schreier extensions. We first define $\tau \colon A' \times B \to B''$ by putting
\[ \tau(a', b) = \alpha'' g(a') + \zeta(b). \]
It is a morphism of monoids, since
\[ \tau((a'_1, b_1) + (a'_2, b_2)) = \tau(a'_1 + a'_2, b_1 + b_2) = \alpha'' g(a'_1 + a'_2) + \zeta(b_1 + b_2) = \]
\[ = \alpha'' g(a'_1) + \alpha'' g(a'_2) + \zeta(b_1) + \zeta(b_2), \]
while
\[ \tau(a'_1, b_1) + \tau(a'_2, b_2) = \alpha'' g(a'_1) + \zeta(b_1) + \alpha'' g(a'_2) + \zeta(b_2), \]
and the two expressions are equal thanks to the centrality of $A''$ in $B''$. The morphism $\tau$ coequalizes $\langle f, 0 \rangle$ and $\langle 0, \alpha \rangle$, since
\[ \tau \langle f, 0 \rangle(a) = \tau(f(a), 0) = \alpha'' gf(a) = \zeta \alpha(a) = \tau(0, \alpha(a)) = \tau \langle 0, \alpha \rangle(a), \]
so that by the universal property of the coequalizer there exists a unique morphism $\zeta' \colon Q \to B''$ such that $\zeta' q = \tau$. Moreover,
\[ \zeta' \alpha' = \zeta' q \langle 1, 0 \rangle = \tau \langle 1, 0 \rangle = \alpha'' g \]
and $\delta'' \zeta' = v \delta',$ because $q$ is surjective and
\[ \delta'' \zeta' q(a', b) = \delta'' \tau(a', b) = \delta''(\alpha'' g(a') + \zeta(b)) = \delta'' \zeta(b) = v \delta(b) = v \delta' q(a', b). \]
The triple $(g, \zeta', k)$ is a morphism of Schreier extensions, because if $n \in N$ and $u'_n = [(0, u_n)]$ is a representative for $\beta',$ then
\[ \zeta'(u'_n) = \zeta'([(0, u_n)]) = \tau(0, u_n) = \zeta(u_n), \]
which is a representative for the Schreier extension $\beta''$ since by assumption $\zeta$ sends representatives to representatives.
Finally, let us prove that $(\zeta', v)$ is a morphism of crossed semimodules. We have to check that, for all $c \in C, a' \in A'$ and $b \in B$, the equality $v(c) *_{\psi''} \zeta'([(a', b)]) = \zeta'(c *_{\psi'} [(a', b)])$ holds. We have
\[ v(c) *_{\psi''} \zeta'([(a', b)]) = v(c) *_{\psi''} \tau(a', b) = \]
\[ = v(c) *_{\psi''} (\alpha'' g(a') + \zeta(b)) = v(c) *_{\psi''} \alpha'' g(a') + v(c) *_{\psi''} \zeta(b) = \]
\[ = \alpha''(\pi'' v(c) *_{\varphi''} g(a')) + v(c) *_{\psi''} \zeta(b) = \alpha''(\pi(c) *_{\varphi''} g(a')) + v(c) *_{\psi''} \zeta(b); \]
then, since $g$ is a morphism of $M$-semimodules and $(\zeta, v)$ is a morphism of crossed semimodules, the last expression is equal to
\[ \alpha''  g(\pi(c) *_{\varphi'} a') + \zeta(c *_{\psi} b) = \tau(\pi(c) *_{\varphi'} a', c *_{\psi} b) = \]
\[ = \zeta'([\pi(c) *_{\varphi'} a', c *_{\psi} b]) = \zeta'(c *_{\psi'} [(a', b)]). \]

As in the case of Schreier extensions, for any monoid $M$ the push forward construction gives us a functor
\[ \mathrm{SExt}^2(M, -) \colon M\text{-}Semimod \to  Set \]
sending a morphism $f \colon (A, \varphi) \to (A', \varphi')$ of $M$-semimodules to the map associating with every crossed Schreier extension inducing $\varphi$ its push forward along $f$. Using again the universal properties of the push forward and of the pullback, one can show that this functor preserves finite products. This allows us to use Theorem \ref{theo canonical monoid structure} again to equip every set $\mathrm{SExt}^2(M, A, \varphi)$ with a canonical commutative monoid structure. The aim of the next sections will be to show that, at least in some special cases, the monoids $\mathrm{SExt}(M, A, \varphi)$ and $\mathrm{SExt}^2(M, A, \varphi)$ can be connected in a six-term exact sequence, induced by a suitable Schreier extensions of cancellative $M$-semimodules.

\section{The equivalence class of zero}
The first step in order to build the six-term exact sequence we are looking for consists in characterizing the crossed Schreier extensions that are equivalent to the zero element of $\mathrm{SExt}^2(M, A, \varphi)$. In order to do that, we introduce the notion of \emph{collapsing} Schreier extension. The terminology here is borrowed from \cite{Holt}, where a particular case of our notion is used to characterize crossed extensions of groups that are equivalent to the zero one. \\

We already recalled in Section \ref{section Schreier ext} that if
\[\xymatrix{{L} \ar@{>->}[r]^-{\sigma} &X \ar@{->>}[r]^-{\zeta} &M}\]
is a Schreier extension whose kernel $L$ is both commutative and cancellative, for every $m\in M$ and $l\in L$ the equation
\[ u_m+\sigma(l)=\sigma(m\ast_{\eta} l)+u_m,\]
where $u_m\in R(\zeta)$ is any representative of $m,$ defines a monoid action
\begin{equation}
\label{eqn:eta}
\eta\colon M\rightarrow\mathrm{End}(L), \ \eta(m)(l)= m\ast_{\eta} l
\end{equation}
of $M$ on $L$. Then, the resulting sequence
\begin{equation}\label{eqn:R(L)}
\xymatrix{0 \ar[r] &L \ar@{>->}[r]^-{\sigma} &X \ar@{->>}[r]^-{\zeta} &M}
\end{equation}
is a crossed Schreier extension with respect to the induced $X$-action
\begin{equation}\label{eqn:action_psi} \xymatrix{\psi=\eta\zeta\colon X \ar@{->>}[r]^-{\zeta} &M \ar[r]^-{\eta} &{\mathrm{End}(L).} } \end{equation}
In this section, any crossed Schreier extension \eqref{eqn:R(L)} coming from an (ordinary) Schreier extension with commutative and cancellative kernel shall be intended with respect to the crossed semimodule structure given by \eqref{eqn:action_psi}.

\begin{definition} \label{def:collapses}
A crossed Schreier extension
\begin{equation*}
\begin{aligned}
\xymatrix{
A \ar@{>->}[r]^-{\alpha} &B \ar@{->>}[rd]_-{\beta} \ar[rr]^-{\delta} & \ &C \ar@{->>}[r]^-{\pi} &{M,} \\
 &\ &N \ar@{>->}[ru]_-{\gamma}&\ &\ &\
}
\end{aligned}
\end{equation*}
is said to \emph{collapse} if there exist a Schreier extension
\[ \xymatrix{L \ar@{>->}[r]^-{\sigma} &X \ar@{->>}[r]^-{\zeta} &M}\]
with $L$ commutative and cancellative, and a morphism of crossed Schreier extensions
\begin{equation}
\label{eqn:collapsing}
\begin{aligned}
\xymatrixrowsep{1.3pc}
\xymatrix{
0 \ar[dd] \ar[r] &L \ar[dd]_-{\chi} \ar@{=}[rd] \ar@{>->}[rr]^-{\sigma} & \ &X \ar@{->>}[dd]^-{\tau} \ar@{->>}[r]^-{\zeta} &{M}  \ar@{=}[dd] \\
 &\ &L \ar[dd]_(.20){\beta\chi} \ar@{>->}[ru]_-{\sigma}&\ &\ &\ \\
{A} \ar@{>->}[r]^-{\alpha} &{B} \ar@{->>}[rd]_-{\beta} \ar[rr]^(.70){\delta} & \ &{C} \ar@{->>}[r]^-{\pi} &{M,} \\
 &\ &{N} \ar@{>->}[ru]_-{\gamma}&\ &\ &\
}
\end{aligned}
\end{equation}
such that $\xymatrixcolsep{1.5pc}\xymatrix{{\tau\colon X} \ar@{->>}[r] &C}$ is a regular Schreier extension.
\end{definition}

For a fixed monoid $M$ and any $M$-semimodule $\big(A,\varphi\colon M\rightarrow\mathrm{End}(A)\big)$, we shall denote by $\mathcal{O}$ the crossed Schreier extension
\begin{equation}
\label{eqn:zero}
\begin{aligned}
\xymatrix{
A \ar@{=}[r] &A \ar[rd] \ar[rr]^-{0} & \ &M \ar@{=}[r] &{M} \\
 &\ &0 \ar[ru] &\ &\ &\
}
\end{aligned}
\end{equation}
given by the trivial crossed semimodule $(A\xlongrightarrow{0}M,\varphi)$. Then the equivalence class $[\mathcal{O}]$ is the zero of $\mathrm{SExt}^2(M, A, \varphi)$. It is clear that $\mathcal{O}$ collapses, by means of the diagram
\begin{equation*}
\begin{aligned}
\xymatrixrowsep{1.3pc}
\xymatrix{
0 \ar[dd] \ar@{=}[r] &0 \ar[dd] \ar@{=}[rd] \ar[rr] & \ &M \ar@{=}[dd] \ar@{=}[r] &{M}  \ar@{=}[dd] \\
 &\ &0 \ar@{=}[dd] \ar[ru] &\ &\ &\ \\
{A} \ar@{=}[r] &{A} \ar[rd] \ar[rr] & \ &{M} \ar@{=}[r] &{M.} \\
 &\ &{0} \ar[ru] &\ &\ &\
}
\end{aligned}
\end{equation*}

We can prove the following:

\begin{proposition} \label{prop:if_lower_collapses_then_upper_collapses}
Given a morphism of crossed Schreier extensions
\begin{equation*}
\begin{aligned}
\xymatrixrowsep{1.3pc}
\xymatrix{
A \ar@{=}[dd] \ar@{>->}[r]^-{\alpha'} \ar[r] &{B'} \ar[dd]_-{f} \ar@{->>}[rd]_-{\beta'} \ar[rr]^-{\delta'} & \ &{C'} \ar[dd]^-{g} \ar@{->>}[r]^-{\pi'} &{M}  \ar@{=}[dd] \\
 &\ &{N'} \ar[dd]_(.20){h} \ar@{>->}[ru]_-{\gamma'}&\ &\ &\ \\
{A} \ar@{>->}[r]^-{\alpha} &{B} \ar@{->>}[rd]_-{\beta} \ar[rr]^(.70){\delta} & \ &{C} \ar@{->>}[r]^-{\pi} &{M,} \\
 &\ &{N} \ar@{>->}[ru]_-{\gamma}&\ &\ &\
}
\end{aligned}
\end{equation*}
with $B'$ commutative, if the lower row collapses, then the upper one collapses.
\end{proposition}

\begin{proof}
Suppose there exists a morphism \eqref{eqn:collapsing} and consider the diagram
\begin{equation*}
\xymatrixcolsep{1.5pc}
\xymatrixrowsep{1.5pc}
\xymatrix{
0 \ar[rr]  \ar[rd] \ar@{=}[dd] &\ &{L'} \ar[rd]^{\chi'} \ar[dd]_(.70){f'} \ar@{=}[rr] &\ &{L'} \ar[rd]^{\beta'\chi'} \ar@{.>}[rr]^{\sigma'} \ar[dd]_(.70){f'} &\ &{X'} \ar@{->>}[rr]^{\pi'\tau'} \ar@{->>}[rd]^{\tau'}   \ar[dd]_(.70){g'} &\ &{M}  \ar@{=}[rd]  \ar@{=}[dd] &\ \\
&{A} \ar@{=}[dd]\ar@{>->}[rr]_(.70){\alpha'} &\ &{B'} \ar[dd]^(.70){f} \ar@{->>}[rr]_(.70){\beta'} &\ &{N'} \ar[dd]^(.70){h} \ar@{>->}[rr]_(.70){\gamma'} &\ &{C'} \ar[dd]^(.70){g} \ar@{->>}[rr]_(.70){\pi'} &\ &{M}  \ar@{=}[dd] \\
0 \ar[rr] \ar[rd]&\ &{L} \ar[rd]_{\chi} \ar@{=}[rr] &\ &{L} \ar[rd]_{\beta\chi} \ar@{>->}[rr]^(.70){\sigma} &\ &{X} \ar@{->>}[rd]_-{\tau} \ar@{->>}[rr]^(.70){\pi\tau} &\ &{M}  \ar@{=}[rd] &\ \\
&{A} \ar@{>->}[rr]_-{\alpha} &\ &{B} \ar@{->>}[rr]_-{\beta} &\ &{N} \ar@{>->}[rr]_-{\gamma} &\ &{C} \ar@{->>}[rr]_-{\pi} &\ &{M,} \\
}
\end{equation*}
where the two squares
\begin{equation*}
\begin{aligned}
\xymatrixcolsep{2.5pc}
\xymatrixrowsep{2.5pc}
\xymatrix{
{L'} \pullback  \ar[r]^-{\chi'} \ar[d]_-{f'} &{B'} \ar[d]^-{f} \\
L \ar[r]_-{\chi} &{B,}
}
\ \ \ \
\xymatrix{
{X'} \pullback  \ar@{->>}[r]^-{\tau'} \ar[d]_-{g'} &{C'} \ar[d]^-{g} \\
X \ar@{->>}[r]_-{\tau} &{C}
}
\end{aligned}
\end{equation*}
are pullbacks and $\sigma'=\langle \sigma f',\gamma'\beta'\chi' \rangle$ is obtained by the universal property of the pullback $X'\cong X\times_C C'$:
\begin{equation*}
\xymatrix{
{L'} \ar@{.>}[rd]|{\sigma'} \ar[rr]^-{\beta'\chi'} \ar[dd]_-{f'} &\ &{N'} \ar[d]^-{\gamma'} \\
&{X'} \pullback  \ar@{->>}[r]^-{\tau'} \ar[d]_-{g'} &{C'} \ar[d]^-{g} \\
{L} \ar[r]_-{\sigma} &X \ar@{->>}[r]_-{\tau} &{C}
}
\end{equation*}
(indeed, $g\gamma'\beta'\chi'=\gamma\beta\chi f'=\tau\sigma f'$).

The monoid $L'$ is commutative and cancellative, as it is isomorphic to a submonoid of $L\times B'$ and $L,$ $B'$ are commutative and cancellative by assumption.

We have to prove that
\[ \xymatrix{ {L'} \ar[r]^-{\sigma'} &{X'} \ar@{->>}[r]^-{\pi'\tau'} &M } \]
is a Schreier extension.

Observe that, since by assumption $\tau$ is a regular Schreier extension, by Lemma \ref{lemma:stability_under_pullbacks} so is $\tau'.$ Then, it follows by Lemma \ref{lemma:composition_of_Schreier} that the composition $\pi'\tau'$ is a Schreier extension, and to conclude we only need to show that $\sigma'$ is a kernel of $\pi'\tau'$.

Now, in the commutative diagram
\[ \xymatrix{
{L'} \ar@{}[rd]|{(1)}  \ar[r]^-{\chi'} \ar[d]_-{f'} &{B'} \ar@{}[rd]|{(2)} \ar[d]^-{f} \ar@{->>}[r]^-{\beta'} &{N'} \ar[d]^-h \\
L \ar[r]_-{\chi} &{B} \ar@{->>}[r]_-{\beta} &{N}
} \]
the square $(1)$ is a pullback by construction, and the square $(2)$ is a pullback by Lemma \ref{lemma:right_square_pullback} applied to the morphism of Schreier extensions
\[
\xymatrix{A \ar@{=}[d] \ar@{>->}[r]^-{\alpha'} &B'  \ar@{}[rd]|{(2)} \ar[d]_-{f} \ar@{->>}[r]^-{\beta'} &N' \ar[d]^-h \\
A \ar@{>->}[r]_-{\alpha} &B \ar@{->>}[r]_-{\beta} &N.
}
\]
Similarly, by Lemma \ref{lemma:general pointed cat}, in the diagram
\[
\xymatrix{
{N'} \ar@{}[rd]|{(3)} \ar[d]_-h \ar@{>->}[r]^-{\gamma'} &{C'} \ar[d]_-g \ar@{->>}[r]^-{\pi'}  &M \ar@{=}[d] \\
{N} \ar@{>->}[r]_-{\gamma} &{C} \ar@{->>}[r]_-{\pi} &M,
}
\]
where $\gamma$ is a kernel of $\pi$ and $\gamma'$ is a kernel of $\pi'$, the left square $(3)$ is a pullback.

Then, the composite square $(1)+(2)+(3)$
\[
 \xymatrix{
{L'} \ar@{}[rd]|{(1)+(2)}  \ar[r]^-{\beta'\chi'} \ar[d]_-{f'} &{N'}  \ar@{}[rd]|{(3)} \ar[d]^-{h} \ar@{>->}[r]^-{\gamma'} &{C'} \ar[d]^-g \\
L \ar[r]_-{\beta\chi} &{N} \ar@{>->}[r]_-{\gamma} &{C}
}
\]
is a pullback, and since it is the same as the outer square $(4)+(5)$ in the diagram
\[
 \xymatrix{
{L'} \ar@{}[rd]|{(4)}  \ar[r]^-{\sigma'} \ar[d]_-{f'} &{X'}  \ar@{}[rd]|{(5)} \ar[d]^-{g'} \ar@{->>}[r]^-{\tau'} &{C'} \ar[d]^-g \\
L \ar[r]_-{\sigma} &{X} \ar@{->>}[r]_-{\tau} &{C,}
}
\]
where $(5)$ is a pullback by construction, we conclude that $(4)$ is a pullback.

This is equivalent to saying that in the diagram
\[
\xymatrix{
{L'} \ar@{}[rd]|{(4)} \ar[d]_-{f'} \ar@{>->}[r]^-{\sigma'} &{X'} \ar[d]_-{g'} \ar@{->>}[r]^-{\pi' \tau'}  &M \ar@{=}[d] \\
{L} \ar@{>->}[r]_-{\sigma} &{X} \ar@{->>}[r]_-{\pi\tau} &M
}
\]
the morphism $\sigma'$ is a kernel of $\pi'\tau'$.
\end{proof}

To study the validity of the converse statement, we need the following:

\begin{lemma}
Consider a crossed Schreier extension
\begin{equation}
\begin{aligned}
\label{eqn:c2}
\xymatrix{
A \ar@{>->}[r]^-{\alpha} &B \ar@{->>}[rd]_-{\beta} \ar[rr]^-{\delta} & \ &C \ar@{->>}[r]^-{\pi} &{M} \\
 &\ &N \ar@{>->}[ru]_-{\gamma}&\ &\ &\
}
\end{aligned}
\end{equation}
where the monoid $B$ is commutative, and denote by $\psi\colon C\rightarrow\mathrm{End}(B)$, $\psi(c)(b)= c\ast_{\psi}b$, the crossed semimodule action of $C$ on $B$. Then the map
\begin{equation} \label{eqn:M-action_on_B}
\vartheta\colon M\rightarrow\mathrm{End}(B), \ \  \vartheta(m)(b)= c\ast_{\psi}b,
\end{equation}
where $c\in C$ is any element such that $\pi(c)=m$, is a well-defined action of $M$ on $B$. (We shall write $\vartheta(m)(b)= m\ast_{\vartheta}b$.)
\end{lemma}

\begin{proof}
We already remarked that in the above situation the monoid $B$ is necessarily cancellative. As a consequence, we have $\gamma(n)\ast_{\psi}b=b$ for every $n\in N$ and $b\in B$, because if $n=\delta(\widetilde{b})\in N=Im(\delta)$ for some $\widetilde{b}\in B$, then
\[ \gamma(n)\ast_{\psi} b+\widetilde{b}=\delta(\widetilde{b})\ast_{\psi} b+\widetilde{b}=\widetilde{b}+b\]
by the crossed semimodule axioms on $\delta$, which entails that $\gamma(n)\ast_{\psi}b=b$ (since $B$ is commutative and cancellative).

It follows that \eqref{eqn:M-action_on_B} is well defined. Indeed, suppose that $c_1,c_2\in C$ are such that $\pi(c_1)=\pi(c_2)=m$, and write $c_1=\gamma(n_1)+v_m$, $c_2=\gamma(n_2)+v_m$ for some representative $v_m\in R(\pi)$. Then
\[ c_1\ast_{\psi}b=\big(\gamma(n_1)+v_m\big)\ast_{\psi}b=\gamma(n_1)\ast_{\psi}\big(v_m\ast_{\psi}b\big)=v_m\ast_{\psi}b,\]
and similarly
\[ c_2\ast_{\psi}b=v_m\ast_{\psi}b,\]
so that in particular $c_1\ast_{\psi}b=c_2\ast_{\psi}b$.

Finally, the fact that $\vartheta$ is a monoid homomorphism (i.e., that it defines a monoid action of $M$ on $B$) is immediate by the facts that by assumption $\varphi$ is an action and $\pi$ is a monoid homomorphism.
\end{proof}

We can now prove that, under some stronger assumptions on the lower row, the converse of Proposition \ref{prop:if_lower_collapses_then_upper_collapses} holds:

\begin{proposition} \label{prop:if_upper_collapses_then_regular_lower_collapses}
Consider a morphism of crossed Schreier extensions of the form
\begin{equation*}
\begin{aligned}
\xymatrixrowsep{1.3pc}
\xymatrix{
A \ar@{=}[dd] \ar@{>->}[r]^-{\alpha'} \ar[r] &{B'} \ar[dd]_-{f} \ar@{->>}[rd]_-{\beta'} \ar[rr]^-{\delta'} & \ &{C'} \ar[dd]^-{g} \ar@{->>}[r]^-{\pi'} &{M}  \ar@{=}[dd] \\
 &\ &{N'} \ar[dd]_(.20){h} \ar@{>->}[ru]_-{\gamma'}&\ &\ &\ \\
{A} \ar@{>->}[r]^-{\alpha} &{B} \ar@{->>}[rd]_-{\beta} \ar[rr]^(.70){\delta} & \ &{C} \ar@{->>}[r]^-{\pi} &{M,} \\
 &\ &{N} \ar@{>->}[ru]_-{\gamma}&\ &\ &\
}
\end{aligned}
\end{equation*}
where the monoid $B$ is commutative and the Schreier extension $\xymatrix{A \ar@{>->}[r]^-{\alpha} &B  \ar@{->>}[r]^-{\beta} &N}$ is regular. Suppose moreover that the crossed semimodule action $\psi\colon C\rightarrow \mathrm{End}(B)$ restricts to an action of $C$ on the representatives of $\beta$, i.e. that $\psi(c)(u)\in R(\beta)$ for any $u\in R(\beta)$. Then, if the upper crossed Schreier extension collapses, the lower one collapses as well.
\end{proposition}

\begin{proof}
Suppose we are given a morphism
\begin{equation*}
\xymatrix{
{0} \ar[d] \ar[r] &{L'} \ar[d]_-{\chi'} \ar@{=}[r] &{L'} \ar[d]_-{\beta'\chi'}  \ar@{>->}[r]^-{\sigma'} &{X'} \ar@{->>}[d]^-{\tau'}  \ar@{->>}[r]^-{\pi'\tau'} &{M} \ar@{=}[d] \\
{A} \ar@{>->}[r]_-{\alpha'} &{B'} \ar@{->>}[r]_-{\beta'}  &{N'} \ar@{>->}[r]_-{\gamma'} &{C'} \ar@{->>}[r]_-{\pi'}  &{M}
}
\end{equation*}
of crossed Schreier extensions, with $L'$ commutative and cancellative and $\tau'$ a regular Schreier extension. Then, since every element of $L'$ is a representative for the identity morphism $1_{L'}$ and
\begin{equation*}
\begin{aligned}
\xymatrix{
0 \ar[d] \ar[r] &{L'} \ar[d]_-{\chi'} \ar@{=}[r] &{L'} \ar[d]^-{\beta'\chi'} \\
A \ar@{>->}[r]_-{\alpha'} &{B'} \ar@{->>}[r]_-{\beta'} &{N',}
}
\ \ \ \
\xymatrix{
A \ar@{=}[d] \ar@{>->}[r]^-{\alpha'} &{B'} \ar[d]_-f \ar@{->>}[r]^-{\beta'} &{N'}\ar[d]^-h \\
A \ar@{>->}[r]_-{\alpha} &{B} \ar@{->>}[r]_-{\beta'} &{N}
}
\end{aligned}
\end{equation*}
are morphisms of Schreier extensions, the composite morphism $f\chi'\colon L'\rightarrow B$ factors through the submonoid $R(\beta)\subseteq B$ (using the fact that $\beta$ is a regular Schreier extension). Thus, we have a commutative square
\[ \xymatrix{{L'} \ar[r]^-{\chi'} \ar@{.>}[d]_-{f'} &{B'} \ar[d]^-f \\ {R(\beta)} \ar@{>->}[r] &{B} } \]
for a unique $f'.$

Now, if $\eta'\colon M\rightarrow \mathrm{End}(L')$ denotes the action \eqref{eqn:eta} induced by the fact that $\xymatrixcolsep{2.3pc}\xymatrix{{L'} \ar@{>->}[r]^-{\sigma'} &{X'} \ar@{->>}[r]^-{\zeta'=\pi'\tau'} &M }$ is a Schreier extension with commutative and cancellative kernel, the morphism $f\chi'\colon(L',\eta')\rightarrow(B,\vartheta)$ is a morphism of $M$-semimodules with respect to the $M$-action \eqref{eqn:M-action_on_B} on $B$. Indeed, by assumption
\[
\xymatrix{
{L'} \ar[d]_-{\chi'} \ar@{>->}[r]^-{\sigma'} &{X'} \ar@{->>}[d]^-{\tau'} \\
{B'} \ar[d]_-{f} \ar[r]^-{\delta'} &{C'} \ar[d]^-{g} \\
{B} \ar[r]_-{\delta} &{C}
}
\]
are morphisms of crossed semimodules with respect to the actions $\nu'=\eta'\zeta'$ of $X'$ on $L',$ $\psi'$ of $C'$ on $B'$ and $\psi$ of $C$ on $B,$ so that $f\chi'(x' *_{\nu'} l')=g\tau'(x')*_{\psi} f\chi'(l')$ for every $x'\in X'$ and $l'\in L'$. Next, we have by definition $m *_{\eta'} l'=w'_m *_{\nu'}l'$ with respect to any representative $w'_m\in R(\zeta'=\pi'\tau')$ of $m$, so that
\[ f\chi'(m *_{\eta'}l')=f\chi'(w'_m *_{\nu'}l')=g\tau'(w'_m) *_{\psi} f\chi'(l').\]
Then, as $\pi\big(g\tau'(w'_m)\big)=\zeta'(w'_m)=m,$ we conclude by the definition of $\vartheta$ that
\[ f\chi'(m *_{\eta'}l')=m *_{\vartheta} f\chi'(l'). \]
Since by assumption $\psi$ restricts to a $C$-action on $R(\beta)$ (so that $\vartheta$ restricts to an action of $M$ on $R(\beta)$), it follows that $f'\colon(L',\eta')\rightarrow(R(\beta),\vartheta)$ is a morphism of $M$-semimodules.

Moreover, it is easy to observe that the diagrams
\begin{equation*}
\begin{aligned}
\xymatrix{
0 \ar[d] \ar[r] &{L'} \ar[d]_-{f'} \ar@{=}[r] &{L'} \ar[d]^-{f'} \\
0 \ar[r] &{R(\beta)} \ar@{=}[r] &{R(\beta),}
}
\ \  \ \
\xymatrix{
0 \ar[d] \ar[r] &{R(\beta)} \ar@{>->}[d] \ar@{=}[r] &{R(\beta)}\ar@{->>}[d]^-{\beta_|} \\
A \ar@{>->}[r]_-{\alpha} &{B} \ar@{->>}[r]_-{\beta'} &{N}
}
\end{aligned}
\end{equation*}
are morphisms of Schreier extensions, where $\beta_|$ denotes the restriction of $\beta$ to the representatives (it is surjective, by the definition of Schreier extension).

We can therefore consider the push forward of $\xymatrix{{L'} \ar@{>->}[r]^-{\sigma'} &{X'} \ar@{->>}[r]^-{\pi'\tau'} &{M} }$ along $f'$, yielding a Schreier extension $\overline{\pi}$ and a morphism of Schreier extensions
\[
\xymatrix{
{L'} \ar[d]_-{f'} \ar@{>->}[r]^-{\sigma'} &{X'} \ar[d]_-{g'} \ar@{->>}[r]^-{\pi'\tau'} &{M} \ar@{=}[d] \\
{R(\beta)} \ar@{>->}[r]_-{\sigma} &{X} \ar@{->>}[r]_-{\overline{\pi}} &{M,}
}
\]
and the universal property of the push forward guarantees the existence of a unique $\tau$ such that $\tau g'=g\tau'$, and making the following diagram commute:
\begin{equation*}
\xymatrix{
{L'} \ar[d]_-{f'} \ar@{>->}[r]^-{\sigma'} &{X'} \ar@/^1.3pc/[dd]^(.80){g\tau'} \ar[d]_-{g'} \ar@{->>}[r]^-{\pi'\tau'} &{M} \ar@{=}[d] \\
{R(\beta)} \ar[d]_-{\beta_|} \ar@{>->}[r]_-{\sigma} &{X} \ar@{.>}[d]_-{\tau} \ar@{->>}[r]_-{\overline{\pi}} &{M} \ar@{=}[d] \\
N \ar@{>->}[r]_-{\gamma} &{C} \ar@{->>}[r]_-{\pi} &{M.}
}
\end{equation*}
The morphism $\tau$ is surjective, by the Short Five Lemma applied to
\begin{equation}
\label{eqn:tau}
\begin{aligned}
\xymatrix{
{R(\beta)} \ar@{->>}[d]_-{\beta_|} \ar@{>->}[r]^-{\sigma} &{X} \ar[d]_-{\tau} \ar@{->>}[r]^-{\overline{\pi}} &{M} \ar@{=}[d] \\
N \ar@{>->}[r]_-{\gamma} &{C} \ar@{->>}[r]_-{\pi} &{M.}
}
\end{aligned}
\end{equation}
To conclude, it is therefore enough to consider the commutative diagram
\[
\xymatrixcolsep{1.5pc}
\xymatrixrowsep{1.5pc}
\xymatrix{
0 \ar[rr]  \ar[rd] \ar@{=}[dd] &\ &{L'} \ar[rd]^{\chi'} \ar[dd]_(.70){f'} \ar@{=}[rr] &\ &{L'} \ar[rd]^{\beta'\chi'} \ar[rr]^{\sigma'} \ar[dd]_(.70){f'} &\ &{X'} \ar@{->>}[rr]^{\pi'\tau'} \ar@{->>}[rd]^{\tau'}   \ar[dd]_(.70){g'} &\ &{M}  \ar@{=}[rd]  \ar@{=}[dd] &\ \\
&{A} \ar@{=}[dd]\ar@{>->}[rr]_(.70){\alpha'} &\ &{B'} \ar[dd]^(.70){f} \ar@{->>}[rr]_(.70){\beta'} &\ &{N'} \ar[dd]^(.70){h} \ar@{>->}[rr]_(.70){\gamma'} &\ &{C'} \ar[dd]^(.70){g} \ar@{->>}[rr]_(.70){\pi'} &\ &{M}  \ar@{=}[dd] \\
0 \ar[rr] \ar[rd]&\ &{R(\beta)} \ar@{>->}[rd] \ar@{=}[rr] &\ &{R(\beta)} \ar@{->>}[rd]_{\beta_|} \ar@{>->}[rr]^(.70){\sigma} &\ &{X} \ar@{->>}[rd]_-{\tau} \ar@{->>}[rr]^(.70){\overline{\pi}} &\ &{M}  \ar@{=}[rd] &\ \\
&{A} \ar@{>->}[rr]_-{\alpha} &\ &{B} \ar@{->>}[rr]_-{\beta} &\ &{N} \ar@{>->}[rr]_-{\gamma} &\ &{C} \ar@{->>}[rr]_-{\pi} &\ &{M,} \\
}
\]
provided that we show that $\tau$ is a regular Schreier extension.

To this end, observe that since in \eqref{eqn:tau} the left-hand side square is a pullback, we have $Ker(\tau)\cong Ker(\beta_|)\cong U(A),$ the group of invertible elements of $A=Ker(\beta)$ (indeed, given $a\in A,$ one has $\alpha(a)\in R(\beta)$ if and only if $a$ is invertible in $A$). Thus, we can realize the kernel of $\tau$ by a morphism $\kappa$ as in the following commutative diagram
\begin{equation}
\label{eqn:tau_is_Schreier}
\begin{aligned}
\xymatrix{
{U(A)} \ar@{>->}[d]_-{\alpha_|} \ar@{=}[r] &{U(A)} \ar@{>->}[d]^-{\kappa} \ar[r] &0 \ar[d] \\
{R(\beta)} \ar@{->>}[d]_-{\beta_|} \ar@{>->}[r]^-{\sigma} &{X} \ar[d]_-{\tau} \ar@{->>}[r]^-{\overline{\pi}} &{M} \ar@{=}[d] \\
N \ar@{>->}[r]_-{\gamma} &{C} \ar@{->>}[r]_-{\pi} &{M,}
}
\end{aligned}
\end{equation}
whose three rows, as well as the first and last columns, are Schreier extensions.

Let $x\in X$. Since the kernel $U(A)$ is a group, to prove that $\tau$ is a (necessarily regular) Schreier extension, we have to show that $x$ itself acts as a representative for every other element in the fibre $\tau^{-1}\big(\tau(x)\big)$.

Indeed, consider a decomposition
\[ x=\sigma(u)+v_{\overline{\pi}(x)}\]
of $x$ with $v_{\overline{\pi}(x)}\in \mathrm{R}(\overline{\pi})$ and $u\in \mathrm{R}(\beta)$, given by the fact that $\overline{\pi}$ is a Schreier extension. If $\tau(x)=\tau(y)$ for some other $y\in X$, then $\overline{\pi}(x)=\overline{\pi}(y),$ so that $y=\sigma(w)+v_{\overline{\pi}(x)}$ for a unique $w\in \mathrm{R}(\beta)$. Now, $\gamma\big(\beta(u)\big)=\tau\big(\sigma(u)\big)$, $\gamma\big(\beta(w)\big)=\tau\big(\sigma(w)\big)$, and since $\tau(y)=\tau(x)$ and $\tau$ preserves the representatives it follows that $\tau\big(\sigma(w)\big)=\tau\big(\sigma(u)\big)$. Being $\gamma$ monomorphic, we conclude that $\beta(w)=\beta(u)$. As $u, w\in \mathrm{R}(\beta)$, we have $w=k(a)+u$ for a unique $a\in U(A)$, so that $\sigma(w)=\kappa(a)+\sigma(u)$ and $y=\kappa(a)+\big(\sigma(u)+v_{\overline{\pi}(x)}\big)=\kappa(a)+x$.
\end{proof}

Now we fix a monoid $M$ and an $M$-semimodule $\big(A, \varphi \colon M \to \mathrm{End}(A)\big)$, and we denote by $ SExt^2_{lreg}(M,A,\varphi)$ the small category whose objects are the \emph{left regular} crossed Schreier extensions of $M$ by $(A,\varphi),$ i.e. the crossed Schreier extensions
\[ \xymatrix{
\mathcal{E}:A \ar@{>->}[r]^-{\alpha} &B \ar@{->>}[rd]_-{\beta} \ar[rr]^-{\delta} & \ &C \ar@{->>}[r]^-{\pi} &{M} \\
 &\ &N \ar@{>->}[ru]_-{\gamma}&\ &\ &\
}\]
satisfying the following conditions:
\begin{enumerate}
\item $\xymatrix{A \ar@{>->}[r]^-{\alpha} &B \ar@{->>}[r]^-{\beta} &N }$ is a regular Schreier extension of commutative monoids;
\item the crossed semimodule action $\psi \colon C \to \mathrm{End}(B)$ restricts to an action of $C$ on the submonoid $R(\beta)\subseteq B$ of representatives of $\beta$;
\item the $M$-action on $A$ induced by $\mathcal{E}$ is the given action $\varphi$,
\end{enumerate}
and whose morphisms are the morphisms of crossed Schreier extensions as in Definition \ref{def morphism crossed Schreier ext}.

\medskip

Since we already know that the zero sequence $\mathcal{O}\in SExt^2_{lreg}(M,A,\varphi)$ (as in \eqref{eqn:zero}) collapses, by Propositions \ref{prop:if_lower_collapses_then_upper_collapses} and \ref{prop:if_upper_collapses_then_regular_lower_collapses} we have at once:

\begin{corollary} \label{cor:conncected_to_zero_then_collapsing}
If a crossed Schreier extension $\mathcal{E}\in SExt^2_{lreg}(M,A,\varphi)$ is equivalent to $\mathcal{O}$, then it collapses.
\end{corollary}

We want to prove that the converse also holds. To do this, we need the following:

\begin{lemma}
Let $\xymatrix{L \ar@{>->}[r]^-{\sigma} &X \ar@{->>}[r]^-{\zeta} &M}$ be a Schreier extension, with $L$ commutative and cancellative. Then, for every cancellative $M$-semimodule $\big(A, \varphi \colon M \to \mathrm{End}(A)\big)$, the sequence
\begin{equation}\label{eqn:P_A(L)}\begin{aligned} \xymatrix{
A \ar@{>->}[r]^-{\langle 1_A,0\rangle} &{A\times L} \ar@{->>}[rd]_-{\pi_L} \ar[rr]^-{\sigma\pi_L} & \ &X \ar@{->>}[r]^-{\zeta} &{M} \\
 &\ &{L} \ar@{>->}[ru]_-{\sigma}&\ &\ &\
}\end{aligned}\end{equation}
(where $\pi_L$ denotes the projection morphism) belongs to $ SExt^2_{lreg}(M,A,\varphi)$.
\end{lemma}

\begin{proof}
Consider the action $\eta$ of $M$ on $L$ as in \eqref{eqn:eta}. Then, when $(A,\varphi)$ is an $M$-semimodule, the morphism
\[ \xymatrix{ {\omega\colon X} \ar@{->>}[r]^-{\zeta} &M \ar[r]^-{\langle \varphi,\eta\rangle} &{\mathrm{End}(A)\times\mathrm{End}(L)} \ar@{>->}[r] &{\mathrm{End}(A\times L)} } \]
is a monoid action of $X$ on $A\times L,$ and the resulting pair $(A\times L\xlongrightarrow{\sigma\pi_L} X,\omega)$ is a crossed semimodule. Thus, when $A$ is also cancellative, \eqref{eqn:P_A(L)} is indeed a crossed Schreier extension, whose induced $M$-action on $A$ is the given action $\varphi$ (by the definition of $\omega$). Finally, the Schreier extension $\xymatrix{A \ar@{>->}[r]^-{\langle 1_A,0\rangle} &{A\times L} \ar@{->>}[r]^-{\pi_L} &L}$ is regular, since its representatives are pairs $(a,l)$ with $l\in L$ (any element) and $a\in U(A)$.
\end{proof}

Observe that, in the situation of the previous lemma, there is always a morphism of crossed Schreier extensions
\begin{equation*}
\begin{aligned}
\xymatrixrowsep{1.3pc}
\xymatrix{
A \ar@{=}[dd] \ar@{>->}[r]^-{\langle 1_A,0\rangle} \ar[r] &{A\times L} \ar@{->>}[dd]_-{\pi_A} \ar@{->>}[rd]_-{\pi_L} \ar[rr]^-{\sigma\pi_L} & \ &{X} \ar@{->>}[dd]^-{\zeta} \ar@{->>}[r]^-{\zeta} &{M}  \ar@{=}[dd] \\
 &\ &{L} \ar[dd] \ar@{>->}[ru]_-{\sigma}&\ &\ &\ \\
{A} \ar@{=}[r] &{A} \ar[rd] \ar[rr]^(.70){0} & \ &{M} \ar@{=}[r] &{M} \\
 &\ &{0} \ar[ru] &\ &\ &\
}
\end{aligned}
\end{equation*}
on the zero sequence $\mathcal{O}$ \eqref{eqn:zero}. Then we can prove:

\begin{proposition} \label{prop:collapsing_then_conncected_to_zero}
If a crossed Schreier extension
\[ \xymatrix{
\mathcal{E}:A \ar@{>->}[r]^-{\alpha} &B \ar@{->>}[rd]_-{\beta} \ar[rr]^-{\delta} & \ &C \ar@{->>}[r]^-{\pi} &{M} \\
 &\ &N \ar@{>->}[ru]_-{\gamma}&\ &\ &\
}\]
collapses, then it is connected to $\mathcal{O}$ via a span.
\end{proposition}

\begin{proof}
If $\mathcal{E}$ collapses by means of a morphism
\[
\xymatrix{
0 \ar[r] \ar[d] &{L} \ar[d]_-{\chi} \ar@{=}[r]&{L} \ar@{>->}[r]^-{\sigma} \ar[d]_-{\beta\chi} &{X} \ar@{->>}[r]^-{\zeta=\pi\tau} \ar@{->>}[d]^-{\tau} &{M} \ar@{=}[d]\\
{A} \ar@{>->}[r]_-{\alpha} &{B} \ar@{->>}[r]_-{\beta} &{N} \ar@{>->}[r]_-{\gamma} &{C} \ar@{->>}[r]_-{\pi} &{M,}
}
\]
it is enough to consider the commutative diagram
\begin{equation}
\label{eqn:epsilon}
\begin{aligned}
\xymatrix{
{A} \ar@{>->}[r]^-{\alpha} &{B} \ar@{->>}[r]^-{\beta} &{N} \ar@{>->}[r]^-{\gamma} &{C} \ar@{->>}[r]^-{\pi} &{M} \\
A \ar@{=}[u] \ar@{>->}[r]^-{\langle1_A,0 \rangle} \ar@{=}[d] &{A\times L} \ar[u]^-{\varepsilon} \ar@{->>}[d]_-{\pi_A} \ar@{->>}[r]^-{\pi_L} &{L} \ar[u]^-{\beta\chi} \ar@{>->}[r]^-{\sigma} \ar[d] &{X} \ar@{->>}[u]_-{\tau} \ar@{->>}[r]^-{\zeta} \ar@{->>}[d]^-{\zeta} &{M} \ar@{=}[d] \ar@{=}[u] \\
{A} \ar@{=}[r] &{A} \ar[r] &{0} \ar[r] &{M} \ar@{=}[r] &{M,}
}
\end{aligned}
\end{equation}
where $\varepsilon(a,l)=\alpha(a)+\chi(l)$ (it is a monoid homomorphism, because $\alpha(A)$ is central in $B$, and it preserves the representatives, i.e. the pairs $(a, l)$ with $a \in U(A)$, since by assumption $\chi(l) \in R(\beta)$ for all $l \in L$).
\end{proof}

In the context of the above proposition, we do not need to ask for the regularity of the Schreier extension $\beta$. When we restrict our attention to the objects of $ SExt^2_{lreg}(M,A,\varphi)$, though, by Corollary \ref{cor:conncected_to_zero_then_collapsing} and Proposition \ref{prop:collapsing_then_conncected_to_zero} we have at last:

\begin{theorem}
A crossed Schreier extension $\mathcal{E}\in SExt^2_{lreg}(M,A,\varphi)$ is equivalent to the zero crossed Schreier extension \eqref{eqn:zero} if and only if it collapses in the sense of Definition \ref{def:collapses}.
\end{theorem}

\section{Schreier $2$-extensions}
Observe that the results of the previous section apply in particular when the fixed action $\varphi \colon M \to \mathrm{End}(A)$ is trivial. In this case, we can actually dispense with $\delta$ being a crossed semimodule altogether, and consider instead sequences
\begin{equation}\label{eqn:2-Schreier-ext} \xymatrix{
\mathcal{E}:A \ar@{>->}[r]^-{\alpha} &B \ar@{->>}[r]^-{\beta} &N \ar@{>->}[r]^-{\gamma} &C \ar@{->>}[r]^-{\pi} &{M}
}\end{equation}
of monoids and monoid morphisms where both
\[ \xymatrix{A \ar@{>->}[r]^-{\alpha} &B \ar@{->>}[r]^-{\beta} &N,} \ \ \xymatrix{N \ar@{>->}[r]^-{\gamma} &C \ar@{->>}[r]^-{\pi} &M} \]
are Schreier extensions.

\begin{definition}
A sequence $\mathcal{E}$ as in \eqref{eqn:2-Schreier-ext} shall be called a \emph{Schreier} $2$\emph{-extension} (of $M$ by $A$). A morphism $\mathcal{E}'\rightarrow\mathcal{E}$ of Schreier $2$-extensions is given by a commutative diagram
\begin{equation*}
\begin{aligned}
{
\xymatrixcolsep{0.5pc}
\xymatrix{\mathcal{E'} &: \\
\mathcal{E} &:}}
\
\xymatrix{
A' \ar[d]_-{f_1} \ar@{>->}[r]^-{\alpha'} &B' \ar[d]_-{f_2} \ar@{->>}[r]^-{\beta'} &N' \ar[d]_-{f_3} \ar@{>->}[r]^-{\gamma'} &C' \ar[d]_-{f_4} \ar@{->>}[r]^-{\pi'} &{M'} \ar[d]^-{f_5}\\A \ar@{>->}[r]_-{\alpha} &B \ar@{->>}[r]_-{\beta} &N \ar@{>->}[r]_-{\gamma} &C \ar@{->>}[r]_-{\pi} &{M}
}
\end{aligned}
\end{equation*}
such that
\[ \xymatrix{A' \ar[d]_-{f_1} \ar@{>->}[r]^-{\alpha'} &B' \ar[d]_-{f_2} \ar@{->>}[r]^-{\beta'} &N' \ar[d]_-{f_3}\\A \ar@{>->}[r]_-{\alpha} &B \ar@{->>}[r]_-{\beta} &N,} \ \ \xymatrix{N' \ar[d]_-{f_3} \ar@{>->}[r]^-{\gamma'} &C' \ar[d]_-{f_4} \ar@{->>}[r]^-{\pi'} &M' \ar[d]^-{f_5}\\N \ar@{>->}[r]_-{\gamma} &C \ar@{->>}[r]_-{\pi} &M} \]
are morphisms of Schreier ($1$-)extensions.
\end{definition}

In view of the results of the previous section, in the last part of this paper we shall be interested in a specific class of Schreier $2$-extensions:

\begin{definition} \label{def:left-regular}
A Schreier $2$-extension \eqref{eqn:2-Schreier-ext} is said to be \emph{regular} when the monoid $B$ is commutative, $A$ and $N$ are cancellative and the Schreier extensions $\beta$ and $\pi$ are regular.
\end{definition}

Observe that if \eqref{eqn:2-Schreier-ext} is regular, then both $N$ and $A$ are necessarily commutative, since so is $B$, and $B$ is necessarily cancellative,
since so are $A$ and $N$.

\begin{definition}\label{def:LR_2(M,A)}
For a fixed monoid $M$ and a fixed commutative monoid $A$, we shall denote by $ SExt^2_{reg}(M,A)$ the small category whose objects are the regular Schreier $2$-extensions \eqref{eqn:2-Schreier-ext} and whose arrows are the morphisms
\begin{equation}
\label{eqn:mor-2-Sch-ext}
\begin{aligned}
{
\xymatrixcolsep{0.5pc}
\xymatrix{\mathcal{E'} &: \\
\mathcal{E} &:}}
\
\xymatrix{
A \ar@{=}[d] \ar@{>->}[r]^-{\alpha'} &B' \ar[d]_-{f} \ar@{->>}[r]^-{\beta'} &N' \ar[d]_-{h} \ar@{>->}[r]^-{\gamma'} &C' \ar[d]_-{g} \ar@{->>}[r]^-{\pi'} &{M} \ar@{=}[d]\\
A \ar@{>->}[r]_-{\alpha} &B \ar@{->>}[r]_-{\beta} &N \ar@{>->}[r]_-{\gamma} &C \ar@{->>}[r]_-{\pi} &{M}
}
\end{aligned}
\end{equation}
of Schreier $2$-extensions inducing the identity on both $M$ and $A$. Moreover, we will denote by $ {\mathrm{SExt}}^2_{reg}(M, A)$ the set of connected components of $ SExt^2_{reg}(M,A)$. This is the set of equivalence classes of regular Schreier $2$-extensions of $M$ by $A$, where two such extensions are equivalent if there exists a zigzag of morphisms \eqref{eqn:mor-2-Sch-ext} between them.
\end{definition}

Restricting to $ {\mathrm{SExt}}^2_{reg}(M,A)$ the arguments used to observe that $\mathrm{SExt}^2(M, A, \varphi)$ has a canonical commutative monoid structure, and thanks to the fact that both pullbacks and push forwards preserve regular Schreier extensions, we get that $ {\mathrm{SExt}}^2_{reg}(M,A)$ is also a commutative monoid in a natural way. \\

As in Definition \ref{def:collapses}, we can say:

\begin{definition} \label{def:2-Schreier-collapses}
A regular Schreier $2$-extension \emph{collapses} if there exist a Schreier extension $\xymatrix{L \ar@{>->}[r]^-{\sigma} &X \ar@{->>}[r]^-{\zeta} &M, }$ with $L$ commutative and cancellative, and a morphism
\[
\xymatrix{
0 \ar[r] \ar[d] &{L} \ar[d]_-{\chi} \ar@{=}[r]&{L} \ar@{>->}[r]^-{\sigma} \ar[d]_-{\lambda} &{X} \ar@{->>}[r]^-{\zeta} \ar@{->>}[d]^-{\tau} &{M} \ar@{=}[d]\\
{A} \ar@{>->}[r]_-{\alpha} &{B} \ar@{->>}[r]_-{\beta} &{N} \ar@{>->}[r]_-{\gamma} &{C} \ar@{->>}[r]_-{\pi} &{M}
}
\]
of Schreier $2$-extensions such that $\tau$ is a regular Schreier extension of monoids.
\end{definition}
(Observe that in this case the Schreier extension $\zeta$ is necessarily regular, by Corollary \ref{cor:comp_of_reg_Schreier_is_reg_Schreier}.)

Then one can prove, using the results of the previous section:

\begin{proposition}
Given a morphism \eqref{eqn:mor-2-Sch-ext} in $ SExt^2_{reg}(M,A)$, $\mathcal{E}$ collapses if and only if $\mathcal{E}'$ collapses.
\end{proposition}

Indeed:
\begin{itemize}
\item the fact that if $\mathcal{E}$ collapses, then $\mathcal{E}'$ collapses, is proved as in Proposition \ref{prop:if_lower_collapses_then_upper_collapses}, using Lemma \ref{lemma:composition_of_Schreier} and Corollary \ref{cor:comp_of_reg_Schreier_is_reg_Schreier};
\item the fact that if $\mathcal{E}'$ collapses, then $\mathcal{E}$ collapses, is proved as in Proposition \ref{prop:if_upper_collapses_then_regular_lower_collapses} (again, using Corollary \ref{cor:comp_of_reg_Schreier_is_reg_Schreier} and the stability of regular Schreier extensions under push forwards), which is now simplified by the fact that there are no actions involved (so that there is no need to resort to the action \eqref{eqn:M-action_on_B}, and the push forward of $\xymatrix{L' \ar@{>->}[r]^-{\sigma'} &X \ar@{->>}[r]^-{\zeta'} &M}$ along $f'\colon L'\rightarrow R(\beta)$ is to be considered with respect to the trivial action of $M$ on $R(\beta)$).
\end{itemize}

\medskip

As for Corollary \ref{cor:conncected_to_zero_then_collapsing}, it follows that if $\mathcal{E}\in SExt^2_{reg}(M,A)$ is equivalent to the trivial Schreier $2$-extension
\begin{equation}\label{eqn:O-2}
\xymatrix{\mathcal{O}:A \ar@{=}[r] &A \ar[r] &0 \ar[r] &M \ar@{=}[r] &M }
\end{equation}
of $M$ by $A$, then $\mathcal{E}$ collapses.

Conversely, observe that if $\xymatrix{\mathbb{L}:L \ar@{>->}[r]^-{\sigma} &X \ar@{->>}[r]^-{\zeta} &M}$ is a regular Schreier extension with $L$ commutative and cancellative, then for every commutative monoid $A$ the sequence
\[ \xymatrix{A \ar@{>->}[r]^-{\langle 1_A,0 \rangle} &{A\times L} \ar@{->>}[r]^-{\pi_L} &L \ar@{>->}[r]^-{\sigma} &X \ar@{->>}[r]^-{\zeta} &M }\]
is in $ SExt^2_{reg}(M,A)$. Then, the same proof of Proposition \ref{prop:collapsing_then_conncected_to_zero} shows that if a Schreier $2$-extension $\mathcal{E}\in SExt^2_{reg}(M,A)$, as in \eqref{eqn:2-Schreier-ext}, collapses by means of a Schreier extension $\mathbb{L}$ as above, then it is connected to $\mathcal{O}$ via a span (using the fact that by assumption $B$ is commutative to guarantee that the morphism $\varepsilon$ in \eqref{eqn:epsilon} is well defined).

We conclude that we have:

\begin{theorem} \label{thm:zero}
An object $\mathcal{E}\in SExt^2_{reg}(M,A)$ is equivalent to $\mathcal{O}$ \eqref{eqn:O-2} if and only if it collapses in the sense of Definition \ref{def:2-Schreier-collapses}.
\end{theorem}

\section{A six-term exact sequence}
We now have all the ingredients to build a six-term exact sequence arising from a suitable Schreier extension of commutative and cancellative monoids. In this case, by exact sequence we shall mean a sequence of monoids and monoids morphisms such that the image of each morphism coincides with the kernel of the next one. \\

For any monoid $M$ and any commutative monoid $A,$ let us denote by $\mathrm{SExt}_{reg}(M, A)$ the commutative monoids of isomorphism classes of Schreier extensions inducing the trivial $M$-semimodule structure on $A$. The main result of this section is the following:

\begin{theorem}
Suppose that
\begin{equation}\label{eqn:AA'A''}
\xymatrix{\mathbb{A}:A \ar@{>->}[r]^-{f} &{A'} \ar@{->>}[r]^-{g} &{A''} }
\end{equation}
is a regular Schreier extension of commutative and cancellative monoids, admitting morphisms
\begin{equation}\label{eqn:st}
\begin{aligned}
\xymatrix{
0 \ar[r] \ar[d] &{A'} \ar@{=}[r] \ar[d]_-{s} &{A'} \ar@{->>}[d]^-g \\
A \ar[d]_-{f} \ar@{>->}[r]^-{f} &{A'} \ar[d]_-{t} \ar@{->>}[r]^-{g} &{A''} \ar[d] \\
{A'} \ar@{=}[r] &{A'} \ar[r] &0
}
\end{aligned}
\end{equation}
of Schreier extensions. Then, for every monoid $M$, there results a six-term exact sequence
\begin{equation}
\label{eqn:six}
\begin{aligned}
\xymatrixcolsep{1.5pc}
\xymatrix{
{\mathrm{SExt}_{reg}(M,A)} \ar[r]^-{f^\ast} &{\mathrm{SExt}_{reg}(M,A')}\ar[r]^-{g^\ast}  &{\mathrm{SExt}_{reg}(M,A'')} \ar[dl]_-h  &\ \\
&{\mathrm{SExt}^2_{reg}(M,A)} \ar[r]_-{f^\ast}  &{\mathrm{SExt}^2_{reg}(M,A')} \ar[r]_-{g^\ast} &{\mathrm{SExt}^2_{reg}(M,A'')}
}
\end{aligned}
\end{equation}
of monoids, where:
\begin{itemize}
\item[$-$] for $[\mathbb{E}]\in \mathrm{SExt}_{reg}(M,A)$, $f^\ast([\mathbb{E}])=[f^\ast(\mathbb{E})]$ is obtained by pushing forward $\mathbb{E}$ along $f$, and $g^\ast([\mathbb{E'}])=[g^\ast(\mathbb{E'})]$ is obtained by pushing forward $[\mathbb{E'}]\in \mathrm{SExt}_{reg}(M,A')$ along $g$;
\item[$-$] similarly, $f^\ast([\mathcal{E}])=[f^\ast(\mathcal{E})]$ and $g^\ast([\mathcal{E}'])=[g^\ast(\mathcal{E}')]$ are defined by means of the push forward of Schreier $2$-extensions, when $[\mathcal{E}]\in \mathrm{SExt}^2_{reg}(M,A)$ and $[\mathcal{E}']\in \mathrm{SExt}^2_{reg}(M,A')$;
\item[$-$] $h$ is defined by glueing the short exact sequence \eqref{eqn:AA'A''} on the left:
\[ \xymatrix{{[A''} \ar@{>->}[r]^-{\alpha''} &{B''} \ar@{->>}[r]^-{\pi''} &{M]} } \xmapsto{\ \ h \ \ } \xymatrix{[A \ar@{>->}[r]^-{f} &{A'} \ar@{->>}[r]^-{g} &{A''} \ar@{>->}[r]^-{\alpha''} &{B''} \ar@{->>}[r]^-{\pi''} &{M].} }\]
\end{itemize}
\end{theorem}

\begin{proof}
The verification that the maps appearing in \eqref{eqn:six} are monoid morphisms is straightforward. We start, then, by proving the exactness of \eqref{eqn:six} at $\mathrm{SExt}_{reg}(M,A')$.
\begin{itemize}
\item $Im(f^\ast)\subseteq Ker(g^\ast)$: Let $\xymatrix{{[\mathbb{E}:A} \ar@{>->}[r]^-{\alpha} &{B} \ar@{->>}[r]^-{\pi} &{M]} }\in  \mathrm{SExt}_{reg}(M,A)$. Since $gf=0$, the push forward $g^\ast\big(f^\ast(\mathbb{E})\big)$
\[
\begin{aligned}
{
\xymatrixcolsep{0.5pc}
\xymatrixrowsep{1.8pc}
\xymatrix{
{\mathbb{E}} &:\\
{f^\ast(\mathbb{E})} &: \\
{g^\ast\big(f^\ast(\mathbb{E})\big)} &:
}}
{
\xymatrix{
{A} \ar@{>->}[d]_-{f} \ar@{>->}[r]^-{\alpha} &{B} \ar[d]_-{f'} \ar@{->>}[r]^-{\pi} &{M} \ar@{=}[d] \\
{A'} \ar@{->>}[d]_-{g} \ar@{>->}[r]^-{\alpha'} &{B'} \ar[d]_-{g'} \ar@{->>}[r]^-{\pi'} &{M}  \ar@{=}[d] \\
{A''} \ar@{>->}[r]_-{\alpha''} &{B''} \ar@{->>}[r]_-{\pi''} &{M}
}}
\end{aligned}
\]
is the same as the push forward
\[
\begin{aligned}
{
\xymatrixcolsep{0.5pc}
\xymatrixrowsep{1.8pc}
\xymatrix{
{\mathbb{E}} &:\\
{t_A^\ast(\mathbb{E})} &: \\
{i_{A''}^\ast\big(t_A^\ast(\mathbb{E})\big)} &:
}}
{
\xymatrixcolsep{2.5pc}
\xymatrix{
{A} \ar[d]_-{t_A} \ar@{>->}[r]^-{\alpha} &{B} \ar[d]_-{\pi} \ar@{->>}[r]^-{\pi} &{M} \ar@{=}[d] \\
{0} \ar[d]_-{i_{A''}} \ar[r] &{M} \ar[d]_-{\langle 0,1_M \rangle} \ar@{=}[r] &{M}  \ar@{=}[d] \\
{A''} \ar@{>->}[r]_-{\langle 1_{A''},0\rangle} &{A''\times M} \ar@{->>}[r]_-{\pi_M} &{M}
}}
\end{aligned}
\]
of $\mathbb{E}$ along the zero morphism $\xymatrix{A \ar[r]^-{t_A} &0 \ar[r]^-{i_{A''}} &{A''.}}$ (As always, $\pi_M$ denotes the projection morphism on $M.$) Since $\xymatrixcolsep{2.5pc}\xymatrix{{[A''} \ar@{>->}[r]^-{\langle 1_{A''},0 \rangle} &{A''\times M} \ar@<.5ex>[r]^-{\pi_M} &{M]} \ar@<.5ex>[l]^-{\langle 0,1_M\rangle} }=0$ in $\mathrm{SExt}_{reg}(M,A''),$ we have that indeed $\big[g^\ast\big(f^\ast(\mathbb{E})\big)\big]=0$.

\item $Ker(g^\ast)\subseteq Im(f^\ast)$: Let $\xymatrix{{[\mathbb{E}':A'} \ar@{>->}[r]^-{\alpha'} &{B'} \ar@{->>}[r]^-{\pi'} &{M]} }\in \mathrm{SExt}_{reg}(M,A')$ be such that $[g^\ast(\mathbb{E}')]=0$ in $\mathrm{SExt}_{reg}(M,A'')$. This means that in the push forward
\begin{equation}
\label{eqn:push_g}
\begin{aligned}
{
\xymatrixcolsep{0.5pc}
\xymatrixrowsep{1.8pc}
\xymatrix{
{\mathbb{E}'} &:\\
{g^\ast(\mathbb{E}')} &:
}}
{
\xymatrix{
{A'} \ar@{->>}[d]_-{g} \ar@{}[rd]|{(1)} \ar@{>->}[r]^-{\alpha'} &{B'} \ar[d]_-{g'} \ar@{->>}[r]^-{\pi'} &{M}  \ar@{=}[d] \\
{A''} \ar@{>->}[r]_-{\alpha''} &{B''} \ar@{->>}[r]_-{\pi''} &{M}
}}
\end{aligned}
\end{equation}
the lower row is the codomain of some morphism
\[
\xymatrix{
0 \ar[d] \ar[r] &M  \ar[d]_-{\sigma''}  \ar@{=}[r]&M \ar@{=}[d] \\
A'' \ar@{>->}[r]_-{\alpha''} &{B''} \ar@{->>}[r]_-{\pi''} &M
}
\]
of Schreier extensions. Consider then the commutative diagram
\[
\xymatrix{
A \ar@{>->}[dr]_{f} \ar[rr]^{\overline{\alpha}} \ar[dd] &\ &P  \ar[dr]_{\overline{\sigma}} \ar[dd]^(.70){\overline{g}} \ar[rr]^{\overline{g}} &\ &M \ar@{=}[dd] \ar@{=}[dr] &\ \\
 &{A'} \ar[dd]^(.70){g} \ar@{>->}[rr]^(.30){\alpha'} &\ &{B'} \ar[dd]^(.70){g'} \ar@{->>}[rr]^(.30){\pi'} &\ &{M} \ar@{=}[dd]  \\
 0 \ar[rd] \ar[rr] &\ &M \ar[rd]_{\sigma''} \ar@{=}[rr] &\ &M \ar@{=}[dr] &\ \\
  &{A''} \ar@{>->}[rr]_{\alpha''} &\ &{B''}  \ar@{->>}[rr]_{\pi''} &\ &{M,}
}
\]
where $P$ is obtained by a pullback of $g'$ along $\sigma'',$ and $\overline{\alpha}$ is induced by the universal property of the pullback:
\[
\xymatrix{
A \ar@/^1pc/[rrd]^-{\alpha' f} \ar@/_1pc/[rdd]_-{0} \ar@{.>}[rd]|{\exists!\overline{\alpha}} &\ &\ \\
 &{P} \pullback \ar[r]^-{\overline{\sigma}} \ar@{}[rd]|{(2)} \ar[d]_-{\overline{g}} &{B'} \ar[d]^-{g'} \\
 &{M} \ar[r]_-{\sigma''} &{B''.}
}
\]
Since the square $(1)$ in \eqref{eqn:push_g} is a pullback and $f$ is a kernel of $g$, it follows that the square
\[
\xymatrix{
A \ar[r]^-{\overline{\alpha}} \ar[d] &{P} \ar[d]^-{\overline{g}} \\
0 \ar[r] &M
}
\]
is also a pullback, i.e. that $\overline{\alpha}$ is a kernel of $\overline{g}$. Moreover, the morphism $g'$ is a regular epimorphism (by the Short Five Lemma applied to \eqref{eqn:push_g}), and since $(2)$ is a pullback, we have that $\overline{g}$ is a regular epimorphism. If we show that $\overline{g}$ is a regular Schreier extension, we will conclude that $\mathbb{E}'=f^\ast(\xymatrix{A \ar@{>->}[r]^-{\overline{\alpha}} &P \ar@{->>}[r]^-{\overline{g}} &M})$. Again, since $(2)$ is a pullback, to prove that $\overline{g}$ is a regular Schreier extension it is enough to show that so is $g'$, and we have that a kernel of $g'$ is given by $\alpha' f$ (using the fact that $\overline{\alpha}$ is a kernel of $\overline{g}$).

Consider now the commutative diagram
\begin{equation}
\label{eqn:g_prime}
\begin{aligned}
{
\xymatrixcolsep{0.5pc}
\xymatrix{
&\ &\ \\
{\mathbb{E}'} &:\\
{g^\ast(\mathbb{E}')} &:
}}
{\xymatrix{
A \ar@{>->}[d]_-{f} \ar@{=}[r] &A  \ar@{>->}[d]^-{\alpha' f} &\ \\
{A'} \ar@{>->}[r]^-{\alpha'} \ar@{->>}[d]_-{g} &{B'} \ar@{->>}[d]^-{g'} \ar@{->>}[r]^-{\pi'} &M \ar@{=}[d] \\
{A''} \ar@{>->}[r]_-{\alpha''} &{B''} \ar@{->>}[r]_-{\pi''} &{M,}
}}
\end{aligned}
\end{equation}
and let $b'\in B'$. We have $b'=\alpha'(a')+v'_{\pi'(b')}$ for some representative $v'_{\pi'(b')}\in R(\pi')$ and a unique (once $v'_{\pi'(b')}$ is fixed) $a'\in A'$. Further, since $g$ is also a Schreier extension, we have $a'=f(a)+u_{g(a')}$ for some $u_{g(a')}\in R(g)$ and a unique $a\in A$. Thus
\begin{equation}\label{eqn:service}
b'=\alpha'\big(f(a)+u_{g(a')}\big)+v'_{\pi'(b')}=\alpha'f(a)+\alpha'(u_{g(a')})+v'_{\pi'(b')}.
\end{equation}
We claim that $\alpha'(u_{g(a')})+v'_{\pi'(b')}\in B'$ is a representative of $g'(b')$ for $g'$. Indeed, $g'\big(\alpha'(u_{g(a')})+v'_{\pi'(b')}\big)=g'(b')$ by applying $g'$ to \eqref{eqn:service} (since $g'\alpha' f=\alpha'' gf=0$), and if $b'=\alpha'f(\widetilde{a})+\alpha'(u_{g(a')})+v'_{\pi'(b')}$ for some other $\widetilde{a}\in A$, then $b'=\alpha'\big(f(\widetilde{a})+u_{g(a')}\big)+v'_{\pi'(b')}$: thus $f(\widetilde{a})+u_{g(a')}=a'$ because $v'_{\pi'(b')}$ is a representative, so that $f(\widetilde{a})+u_{g(a')}=f(a)+u_{g(a')}$, and hence $\widetilde{a}=a$ because $u_{g(a')}$ is a representative. If $c'\in B'$ is such that $g'(c')=g'(b')$, we have $\pi''g'(c')=\pi''g'(b')$, i.e. $\pi'(b')=\pi'(c')$: then $c'=\alpha'(z')+v'_{\pi'(b')}$ for some $z'\in A'$. Moreover, \[\begin{split}\alpha''g(z')+g'(v'_{\pi'(b')})&=g'\big(\alpha'(z')+v'_{\pi'(b')}\big)\\&=g'(c')\\&=g'(b')\\&=g'\big(\alpha'(a')+v'_{\pi'(b')}\big)\\&=\alpha''g(a')+g'(v'_{\pi'(b')}),\end{split}\] and $g'(v'_{\pi'(b')})\in R(\pi'')$ because $(g,g',1_M)$ is a morphism of Schreier extensions; since $\alpha''$ is monic, it follows that $g(z')=g(a')$, so that $z'=f(y)+u_{g(a')}$ for some $y\in A$, and we have \[ c'=\alpha'(z')+v'_{\pi'(b')}=\alpha'\big(f(y)\big)+\big(\alpha'(u_{g(a')})+v'_{\pi'(b')}\big). \]

Finally, since by assumption the Schreier extension $\pi'$ is regular and the induced $M$-action on $A'$ is trivial (so that the monoid homomorphism $\alpha'$ is central), it follows from Lemma \ref{lemma:regular} that $g'$ is also regular. Then $\overline{g}$ is a regular Schreier extension, by Lemma \ref{lemma:stability_under_pullbacks}.
\end{itemize}
Then we prove the exactness of \eqref{eqn:six} at $\mathrm{SExt}_{reg}(M,A'')$.
\begin{itemize}
\item $Im(g^\ast)\subseteq Ker(h)$: Let $\xymatrix{{[\mathbb{E}':A'} \ar@{>->}[r]^-{\alpha'} &{B'} \ar@{->>}[r]^-{\pi'} &{M]} }\in \mathrm{SExt}_{reg}(M,A')$ and consider the push forward
\[
\begin{aligned}
{
\xymatrixcolsep{0.5pc}
\xymatrixrowsep{1.8pc}
\xymatrix{
{\mathbb{E}'} &:\\
{g^\ast(\mathbb{E}')} &:
}}
{
\xymatrix{
{A'} \ar@{->>}[d]_-{g} \ar@{>->}[r]^-{\alpha'} &{B'} \ar[d]_-{g'} \ar@{->>}[r]^-{\pi'} &{M}  \ar@{=}[d] \\
{A''} \ar@{>->}[r]_-{\alpha''} &{B''} \ar@{->>}[r]_-{\pi''} &{M}
}}
\end{aligned}
\]
of $\mathbb{E}'$ along $g.$ We have to prove that
\[ \xymatrix{[h\big(g^\ast(\mathbb{E}')\big):A \ar@{>->}[r]^-{f} &{A'} \ar@{->>}[r]^-{g} &{A''} \ar@{>->}[r]^-{\alpha''} &{B''} \ar@{->>}[r]^-{\pi''} & M] } = 0 \]
in $ {\mathrm{SExt}}^2_{reg}(M,A)$, i.e. that $h\big(g^\ast(\mathbb{E}')\big)$ collapses in the sense of Definition \ref{def:2-Schreier-collapses} (by Theorem \ref{thm:zero}).

First, observe that since by assumption both $\mathbb{E}'$ and the Schreier extension of commutative monoids \eqref{eqn:AA'A''} are regular, the sequence $h\big(g^\ast(\mathbb{E}')\big)$ is indeed a regular Schreier $2$-extension in the sense of Definition \ref{def:left-regular}. Moreover, as in the proof of $Ker(g^\ast)\subseteq Im(f^\ast)$ in the previous point, we have that the morphism $g'$ is a regular Schreier extension. Thus, to conclude that $h\big(g^\ast(\mathbb{E}')\big)$ collapses, it is enough to consider the morphism
\[
\xymatrix{
0 \ar[r] \ar[d] &{A'} \ar[d]_-{s} \ar@{=}[r] &{A'} \ar@{->>}[d]_-{g} \ar@{>->}[r]^-{\alpha'} &{B'} \ar@{->>}[d]^-{g'} \ar@{->>}[r]^-{\pi'} &{M} \ar@{=}[d] \\
A \ar@{>->}[r]_-{f} &{A'} \ar@{->>}[r]_-{g} &{A''} \ar@{>->}[r]_-{\alpha''} &{B''} \ar@{->>}[r]_-{\pi''} &{M}
}
\]
of Schreier $2$-extensions, constructed using the morphism $s$ in \eqref{eqn:st} given by assumption. (Observe that here we cannot replace $s$ with the identity $1_{A'}$ in the diagram above, as it would perhaps seem more natural to do offhand, because $R(g)\neq A'$ if $A$ is not a group.)
\item $ Ker(h)\subseteq Im(g^\ast)$: Let $\xymatrix{{[\mathbb{E}'':A''} \ar@{>->}[r]^-{\alpha''} &{B''} \ar@{->>}[r]^-{\pi''} &{M]} }\in \mathrm{SExt}_{reg}(M,A'')$ be such that $\xymatrix{[A \ar@{>->}[r]^-{f} &{A'} \ar@{->>}[r]^-{g} &{A''} \ar@{>->}[r]^-{\alpha''} &{B''} \ar@{->>}[r]^-{\pi''} &{M]} } = 0$ in $ {\mathrm{SExt}}^2_{reg}(M,A)$. Then there exists a morphism
\[
\xymatrixcolsep{2.5pc}
\xymatrix{
0 \ar[r] \ar[d] &{L} \ar[d]_-{\chi} \ar@{=}[r] &{L} \ar[d]_-{g\chi} \ar@{>->}[r]^-{\sigma} &{X} \ar@{->>}[r]^-{\zeta=\pi''\tau} \ar@{->>}[d]^-{\tau} &{M} \ar@{=}[d] \\
A \ar@{>->}[r]_-{f} &{A'} \ar@{->>}[r]_-{g} &{A''} \ar@{>->}[r]_-{\alpha''} &{B''} \ar@{->>}[r]_-{\pi''} &{M}
}
\]
of Schreier $2$-extensions (with $\tau$ a regular Schreier extension), for some Schreier extension $\xymatrix{\mathbb{L}:L \ar@{>->}[r]^-{\sigma} &{X} \ar@{->>}[r]^-{\zeta} &{M}}$, with $L$ commutative and cancellative, which is necessarily regular by Corollary \ref{cor:comp_of_reg_Schreier_is_reg_Schreier}. Consider now the push forward $\mathbb{E}'$ of $\mathbb{L}$ along $\chi$:
\[
\begin{aligned}
{
\xymatrixcolsep{0.5pc}
\xymatrix{
{\mathbb{L}} &:\\
{\mathbb{E}'} &:
}}
{
\xymatrix{
{L} \ar[d]_-{\chi} \ar@{>->}[r]^-{\sigma} &{X} \ar[d]_-{\chi'} \ar@{->>}[r]^-{\zeta} &{M}  \ar@{=}[d] \\
{A'} \ar@{>->}[r]_-{\alpha'} &{B'} \ar@{->>}[r]_-{\pi'} &{M.}
}}
\end{aligned}
\]
Then, by the universal property of the push forward, there exists a unique morphism $g'$ making the diagram
\[
\begin{aligned}
{
\xymatrixcolsep{0.5pc}
\xymatrix{
{\mathbb{L}} &:\\
{\mathbb{E}'} &: \\
{\mathbb{E}''} &:
}}
{
\xymatrix{
{L} \ar[d]_-{\chi} \ar@{>->}[r]^-{\sigma} &{X} \ar@/^1pc/[dd]^(.70){\tau} \ar[d]_-{\chi'} \ar@{->>}[r]^-{\zeta} &{M}  \ar@{=}[d] \\
{A'} \ar@{->>}[d]_-{g} \ar@{>->}[r]^-{\alpha'} &{B'} \ar@{.>}[d]_-{\exists! g'} \ar@{->>}[r]^-{\pi'} &{M} \ar@{=}[d] \\
{A''} \ar@{>->}[r]_-{\alpha''} &{B''} \ar@{->>}[r]_-{\pi''} &{M}
}}
\end{aligned}
\]
commute, showing that $\mathbb{E}''=g^\ast(\mathbb{E}')$.
\end{itemize}
We come to the exactness of \eqref{eqn:six} at $ {\mathrm{SExt}}^2_{reg}(M,A)$.
\begin{itemize}
\item $Im(h)\subseteq Ker(f^\ast)$: Let $\xymatrix{{[\mathbb{E}'':A''} \ar@{>->}[r]^-{\alpha''} &{B''} \ar@{->>}[r]^-{\pi''} &{M]} }\in \mathrm{SExt}_{reg}(M,A'')$. We have to show that the push forward $f^\ast\big(h(\mathbb{E}'')\big)$
\[
\begin{aligned}
{
\xymatrixcolsep{0.5pc}
\xymatrixrowsep{1.8pc}
\xymatrix{
{h(\mathbb{E}'')} &:\\
{f^\ast\big(h(\mathbb{E}'')\big)} &:
}}
{
\xymatrix{
A \ar@{>->}[d]_-f \ar@{>->}[r]^-{f} &{A'}\ar[d]_-{\overline{f}} \ar@{->>}[r]^-{g} &{A''} \ar@{=}[d] \ar@{>->}[r]^-{\alpha''} &{B''} \ar@{=}[d] \ar@{->>}[r]^-{\pi''} &{M} \ar@{=}[d] \\
A' \ar@{>->}[r]_-{f'} &{Q} \ar@{->>}[r]_-{g'} &{A''} \ar@{>->}[r]_-{\alpha''} &{B''} \ar@{->>}[r]_-{\pi''} &{M}
}}
\end{aligned}
\]
of $h(\mathbb{E}'')$ along $f$ collapses. To this end, we use the morphism $t$ in \eqref{eqn:st} that we have by assumption. Indeed, by the universal property of the push forward of Schreier extensions, there exists a unique morphism $t'$ as in the diagram
\[
\begin{aligned}
{
\xymatrixcolsep{0.5pc}
\xymatrix{
{\mathbb{A}} &:\\
{f^\ast(\mathbb{A})} &: \\
&\
}}
{
\xymatrix{
{A} \ar@{>->}[d]_-{f} \ar@{>->}[r]^-{f} &{A'} \ar@/^1pc/[dd]^(.70){t} \ar[d]_-{\overline{f}} \ar@{->>}[r]^-{g} &{A''}  \ar@{=}[d] \\
{A'} \ar@{=}[d] \ar@{>->}[r]^-{f'} &{Q} \ar@{.>}[d]_-{\exists! t'} \ar@{->>}[r]^-{g'} &{A''} \ar[d] \\
{A'} \ar@{=}[r] &{A'} \ar[r] &{0.}
}}
\end{aligned}
\]
Then, by the Short Five Lemma for Schreier extensions applied to the commutative diagram
\[
\xymatrixcolsep{2.5pc}
\xymatrix{
{A'} \ar@{=}[d] \ar@{>->}[r]^-{f'} &Q \ar@{->>}[r]^-{g'} \ar[d]^-{\langle t',g' \rangle} &{A''} \ar@{=}[d] \\
{A'} \ar@{>->}[r]_-{\langle 1_{A'},0\rangle} &{A'\times A''} \ar@{->>}[r]_-{\pi_{A''}} &{A'',}
}
\]
we see that $Q\cong A'\times A'',$ so that $f^\ast\big(h(\mathbb{E}'')\big)$ collapses by means of the morphism
\[
\begin{aligned}
{
\xymatrixcolsep{0.5pc}
\xymatrix{
&\ \\
{f^\ast\big(h(\mathbb{E}'')\big)} &:
}}
{
\xymatrixcolsep{2.5pc}
\xymatrix{
0 \ar[d] \ar[r] &{A''}\ar[d]_-{\langle 0,1_{A''} \rangle} \ar@{=}[r] &{A''} \ar@{=}[d] \ar@{>->}[r]^-{\alpha''} &{B''} \ar@{=}[d] \ar@{->>}[r]^-{\pi''} &{M} \ar@{=}[d] \\
A' \ar@{>->}[r]_-{\langle 1_{A'},0 \rangle } &{A'\times A''} \ar@{->>}[r]_-{\pi_{A''}} &{A''} \ar@{>->}[r]_-{\alpha''} &{B''} \ar@{->>}[r]_-{\pi''} &{M.}
}}
\end{aligned}
\]
\item $Ker(f^\ast)\subseteq Im(h)$: Let $\xymatrixcolsep{1.2pc}\xymatrix{
[\mathcal{E}:A \ar@{>->}[r]^-{\alpha} &B \ar@{->>}[r]^-{\beta} &N \ar@{>->}[r]^-{\gamma} &C \ar@{->>}[r]^-{\pi} &{M]}}\in  {\mathrm{SExt}}^2_{reg}(M,A)$ be such that the push forward $f^\ast(\mathcal{E})$
\[
\begin{aligned}
{
\xymatrixcolsep{0.5pc}
\xymatrixrowsep{1.8pc}
\xymatrix{
{\mathcal{E}} &:\\
{f^\ast(\mathcal{E})} &:
}}
{
\xymatrix{
A \ar@{>->}[d]_-f \ar@{>->}[r]^-{\alpha} &{B}\ar[d]_-{f'} \ar@{->>}[r]^-{\beta} &{N} \ar@{=}[d] \ar@{>->}[r]^-{\gamma} &{C} \ar@{=}[d] \ar@{->>}[r]^-{\pi} &{M} \ar@{=}[d] \\
A' \ar@{>->}[r]_-{\alpha'} &{B'} \ar@{->>}[r]_-{\beta'} &{N} \ar@{>->}[r]_-{\gamma} &{C} \ar@{->>}[r]_-{\pi} &{M}
}}
\end{aligned}
\]
of $\mathcal{E}$ along $f$ collapses by means of a morphism
\[
\xymatrixcolsep{2.5pc}
\xymatrix{
0 \ar[r] \ar[d] &{L} \ar[d]_-{\chi} \ar@{=}[r] &{L} \ar[d]_-{\beta'\chi} \ar@{>->}[r]^-{\sigma} &{X} \ar@{->>}[r]^-{\zeta=\pi\tau} \ar@{->>}[d]^-{\tau} &{M} \ar@{=}[d] \\
A' \ar@{>->}[r]_-{\alpha'} &{B'} \ar@{->>}[r]_-{\beta'} &{N} \ar@{>->}[r]_-{\gamma} &{C} \ar@{->>}[r]_-{\pi} &{M}
}
\]
(with $\zeta$ a regular Schreier extension, by Corollary \ref{cor:comp_of_reg_Schreier_is_reg_Schreier}).

By Proposition \ref{prop:collapsing_then_conncected_to_zero}, it follows that there is a span
\[
\begin{aligned}
{
\xymatrixcolsep{0.5pc}
\xymatrixrowsep{2.2pc}
\xymatrix{
{f^\ast(\mathcal{E})} &:\\
&\ \\
{\mathcal{O}'} &:
}}
{\xymatrixcolsep{2.5pc}\xymatrix{
{A'} \ar@{>->}[r]^-{\alpha'} &{B'} \ar@{->>}[r]^-{\beta'} &{N} \ar@{>->}[r]^-{\gamma} &{C} \ar@{->>}[r]^-{\pi} &{M} \\
A' \ar@{=}[u] \ar@{>->}[r]^-{\langle1_{A'},0 \rangle} \ar@{=}[d] &{A'\times L} \ar[u]^-{\varepsilon'} \ar@{->>}[d]_-{\pi_{A'}} \ar@{->>}[r]^-{\pi_L} &{L} \ar[u]^-{\beta'\chi} \ar@{>->}[r]^-{\sigma} \ar[d] &{X} \ar@{->>}[u]_-{\tau} \ar@{->>}[r]^-{\zeta} \ar@{->>}[d]^-{\zeta} &{M} \ar@{=}[d] \ar@{=}[u] \\
{A'} \ar@{=}[r] &{A'} \ar[r] &{0} \ar[r] &{M} \ar@{=}[r] &{M}
}}
\end{aligned}
\]
in $ SExt^2_{reg}(M,A')$ (as in Definition \ref{def:LR_2(M,A)}) connecting $f^\ast(\mathcal{E})$ to the zero Schreier $2$-extension $\mathcal{O}',$ with $\varepsilon'(a',l)=\alpha'(a')+\chi(l)$ ($\varepsilon'$ is a monoid homomorphism because $B'$ is commutative, since by assumption so are $A'$ and $B$). We have to prove that
\[ [\mathcal{E}]=\xymatrix{[h(\mathbb{E}''):A \ar@{>->}[r]^-{f} &{A'} \ar@{->>}[r]^-{g} &{A''} \ar@{>->}[r]^-{\alpha''} &{B''} \ar@{->>}[r]^-{\pi''} & M] } \]
holds in $ {\mathrm{SExt}}^2_{reg}(M,A)$ for some regular Schreier extension $\xymatrixcolsep{1.5pc}\xymatrix{{\mathbb{E}'':A''} \ar@{>->}[r]^-{\alpha''} &{B''} \ar@{->>}[r]^-{\pi''} &{M.} }$
Consider the diagram
\[
\xymatrixcolsep{1.5pc}
\xymatrixrowsep{1.5pc}
\xymatrix{
A \ar@{.>}[rr]^{\overline{\alpha}} \ar@{>->}[rd]_{f} \ar@{=}[dd] &\ &{P} \ar[rd]^{\overline{f}} \ar[dd]_(.70){\overline{\varepsilon}} \ar[rr]^{\pi_L\overline{f}} &\ &{L} \ar@{=}[rd] \ar[rr]^{\sigma} \ar[dd]_(.70){\beta'\chi} &\ &{X} \ar@{->>}[rr]^{\zeta} \ar@{=}[rd] \ar@{->>}[dd]_(.70){\tau} &\ &{M}  \ar@{=}[rd]  \ar@{=}[dd] &\ \\
&{A'} \ar@{=}[dd]\ar@{>->}[rr]_(.60){\langle 1_{A'},0\rangle} &\ &{A'\times L} \ar[dd]^(.70){\varepsilon'} \ar@{->>}[rr]_(.70){\pi_L} &\ &{L} \ar[dd]^(.70){\beta'\chi} \ar@{>->}[rr]_(.70){\sigma} &\ &{X} \ar@{->>}[dd]^(.70){\tau} \ar@{->>}[rr]_(.70){\zeta} &\ &{M}  \ar@{=}[dd] \\
A \ar@{>->}[rr]^(.70){\alpha} \ar@{>->}[rd]_{f} &\ &{B} \ar[rd]_{f'} \ar@{->>}[rr]^(.70){\beta} &\ &{N} \ar@{=}[rd] \ar@{>->}[rr]^(.70){\gamma} &\ &{C} \ar@{=}[rd] \ar@{->>}[rr]^(.70){\pi} &\ &{M}  \ar@{=}[rd] &\ \\
&{A'} \ar@{>->}[rr]_-{\alpha'} &\ &{B'} \ar@{->>}[rr]_-{\beta'} &\ &{N} \ar@{>->}[rr]_-{\gamma} &\ &{C} \ar@{->>}[rr]_-{\pi} &\ &{M,} \\
}
\]
where
\[
\xymatrix{
P \ar[r]^-{\overline{f}} \pullback  \ar[d]_-{\overline{\varepsilon}} &{A'\times L} \ar[d]^-{\varepsilon'} \\
B \ar[r]_-{f'} &{B'}
}
\]
is a pullback  by construction and $\overline{\alpha}\colon A\rightarrow P$ is induced by the universal property of the pullback (by $\alpha$ and $\langle f,0 \rangle$). Since the square
\[
\xymatrix{
A \ar[r]^-{\alpha}  \ar@{>->}[d]_-{f} &{B} \ar[d]^-{f'} \\
{A'} \ar@{>->}[r]_-{\alpha'} &{B'}
}
\]
is a pullback, so is
\[
\xymatrix{
A \ar[r]^-{\overline{\alpha}}  \ar@{>->}[d]_-{f} &{P} \ar[d]^-{\overline{f}} \\
{A'} \ar@{>->}[r]_-{\langle 1_{A'},0\rangle} &{A'\times L,}
}
\]
and it follows that $\overline{\alpha}$ is a kernel of $\pi_L\overline{f}$. Moreover, by Lemma \ref{lemma:right_square_pullback} the square
\[
\xymatrix{
{A'\times L} \ar[r]^-{\pi_L} \ar[d]_-{\varepsilon'} &{L} \ar[d]^-{\beta'\chi} \\
{B'} \ar[r]_-{\beta'} &{N}
}
\]
is also a pullback, so that the same is true for the outer rectangle
\[
\xymatrix{
P \ar@/^2pc/[rr]^-{\pi_L\overline{f}}  \ar[r]^-{\overline{f}} \pullback  \ar[d]_-{\overline{\varepsilon}} &{A'\times L} \pullback \ar[r]^-{\pi_L} \ar[d]_-{\varepsilon'} &{L} \ar[d]^-{\beta'\chi} \\
B \ar@{->>}@/_2pc/[rr]_-{\beta} \ar[r]_-{f'}  &{B'} \ar[r]_-{\beta'} &{N.}
}
\]
Since by assumption the Schreier extension $\beta$ is regular, and regular Schreier extensions are stable under pullbacks (by Lemma \ref{lemma:stability_under_pullbacks}), it follows that $\pi_L\overline{f}$ is a regular Schreier extension of commutative and cancellative monoids, and we conclude that
\[ \xymatrix{A \ar@{>->}[r]^-{\overline{\alpha}} &{P} \ar@{->>}[r]^-{\pi_L\overline{f}} &{L} \ar@{>->}[r]^-{\sigma} &{X} \ar@{->>}[r]^-{\zeta} &{M} } \]
is a regular Schreier $2$-extension.

Now, observe that $g\pi_{A'}\overline{f}\overline{\alpha}=g\pi_{A'}\langle 1_{A'},0\rangle f=gf=0$, so that (being $\pi_L\overline{f}$ a cokernel of its kernel $\overline{\alpha}$) there exists a unique $\psi\colon L\rightarrow A''$
\[
\xymatrix{
A \ar@{>->}[r]^-{\overline{\alpha}} &{P} \ar[d]_-{g\pi_{A'}\overline{f}} \ar@{->>}[r]^-{\pi_L\overline{f}} &{L}  \ar@{.>}[ld]^-{\exists!\psi} \\
&{A''} &\
}
\]
such that $\psi\pi_L\overline{f}=g\pi_{A'}\overline{f}$. Then, if $\mathbb{E}''$ is defined as the push forward
\[
\begin{aligned}
{
\xymatrixcolsep{0.5pc}
\xymatrixrowsep{2.2pc}
\xymatrix{
 &\ \\
{\mathbb{E}''} &:
}}
\xymatrix{
{L} \ar[d]_-{\psi} \ar@{>->}[r]^-{\sigma} &{X} \ar[d]_-{\psi'} \ar@{->>}[r]^-{\zeta} &{M} \ar@{=}[d] \\
{A''} \ar@{>->}[r]_-{\alpha''} &{B''} \ar@{->>}[r]_-{\pi''} &{M}
}
\end{aligned}
\]
of $\xymatrix{ {L} \ar@{>->}[r]^-{\sigma} &{X} \ar@{->>}[r]^-{\zeta} &{M} }$ along $\psi$, the commutative diagram
\[
\begin{aligned}
{
\xymatrixcolsep{0.5pc}
\xymatrixrowsep{2.2pc}
\xymatrix{
{h(\mathbb{E}'')} &:\\
&\ \\
{\mathcal{E}} &:
}}
{\xymatrixcolsep{2.5pc}\xymatrix{
{A} \ar@{>->}[r]^-{f} &{A'} \ar@{->>}[r]^-{g} &{A''} \ar@{>->}[r]^-{\alpha''} &{B''} \ar@{->>}[r]^-{\pi''} &{M} \\
A \ar@{=}[u] \ar@{>->}[r]^-{\overline{\alpha}} \ar@{=}[d] &{P} \ar[u]^-{\pi_{A'}\overline{f}} \ar[d]_-{\overline{\varepsilon}} \ar@{->>}[r]^-{\pi_L\overline{f}} &{L} \ar[u]^-{\psi} \ar@{>->}[r]^-{\sigma} \ar[d]_-{\beta'\chi} &{X} \ar[u]_-{\psi'} \ar@{->>}[r]^-{\zeta} \ar@{->>}[d]^-{\tau} &{M} \ar@{=}[d] \ar@{=}[u] \\
{A} \ar@{>->}[r]_-{\alpha} &{B} \ar@{->>}[r]_-{\beta} &{N} \ar@{>->}[r]_-{\gamma} &{C} \ar@{->>}[r]_-{\pi} &{M}
}}
\end{aligned}
\]
is a span in $ SExt^2_{reg}(M,A)$, showing that $\mathcal{E}$ and $h(\mathbb{E}'')$ are equivalent.
\end{itemize}
Eventually, we prove the exactness of \eqref{eqn:six} at $ {\mathrm{SExt}}^2_{reg}(M,A')$.
\begin{itemize}
\item $Im(f^\ast)\subseteq Ker(g^\ast)$: Consider a class $\xymatrixcolsep{1.5pc}\xymatrix{
[\mathcal{E}:A \ar@{>->}[r]^-{\alpha} &B \ar@{->>}[r]^-{\beta} &N \ar@{>->}[r]^-{\gamma} &C \ar@{->>}[r]^-{\pi} &{M]}}$ in ${\mathrm{SExt}}^2_{reg}(M,A)$. Since $gf=0$, the push forward $g^\ast\big(f^\ast(\mathcal{E})\big)$ can be constructed as
\[
\xymatrixcolsep{2.5pc}
\xymatrix{
{A} \ar[d] \ar@{>->}[r]^-{\alpha} &{B} \ar@{->>}[d]_-{\beta} \ar@{->>}[r]^-{\beta} &{N} \ar@{=}[d] \ar@{>->}[r]^-{\gamma}  &{C} \ar@{->>}[r]^-{\pi} \ar@{=}[d] &M \ar@{=}[d] \\
{0} \ar[d] \ar[r] &{N} \ar[d]_-{\langle 0,1_N \rangle} \ar@{=}[r] &{N}  \ar@{=}[d] \ar@{>->}[r]^-{\gamma} \ar@{=}[d] &{C} \ar@{->>}[r]^-{\pi} \ar@{=}[d] &M \ar@{=}[d] \\
{A''} \ar@{>->}[r]_-{\langle 1_{A''},0\rangle} &{A''\times N} \ar@{->>}[r]_-{\pi_N} &{N} \ar@{>->}[r]_-{\gamma}  &{C} \ar@{->>}[r]_-{\pi} &M.
}
\]
In particular, the lower part of the above diagram shows that
\[ \xymatrixcolsep{2.5pc}\xymatrix{ {A''} \ar@{>->}[r]^-{\langle 1_{A''},0\rangle} &{A''\times N} \ar@{->>}[r]^-{\pi_N} &{N} \ar@{>->}[r]^-{\gamma}  &{C} \ar@{->>}[r]^-{\pi} &M} \]
collapses, so that $g^\ast f^\ast([\mathcal{E}])=0$ in $ {\mathrm{SExt}}^2_{reg}(M,A'')$.

\item $Ker(g^\ast)\subseteq  Im(f^\ast)$: Let a class $\xymatrixcolsep{1.5pc}\xymatrix{
[\mathcal{E}':A' \ar@{>->}[r]^-{\alpha'} &{B'} \ar@{->>}[r]^-{\beta'} &{N'} \ar@{>->}[r]^-{\gamma'} &{C'} \ar@{->>}[r]^-{\pi'} &{M]} }$ in ${\mathrm{SExt}}^2_{reg}(M,A')$ be such that the push forward $g^\ast(\mathcal{E}')$
\[
\begin{aligned}
{
\xymatrixcolsep{0.5pc}
\xymatrixrowsep{1.8pc}
\xymatrix{
{\mathcal{E}'} &:\\
{g^\ast(\mathcal{E}')} &:
}}
{
\xymatrix{
A' \ar@{->>}[d]_-g \ar@{>->}[r]^-{\alpha'} &{B'}\ar[d]_-{g'} \ar@{->>}[r]^-{\beta'} &{N'} \ar@{=}[d] \ar@{>->}[r]^-{\gamma'} &{C'} \ar@{=}[d] \ar@{->>}[r]^-{\pi'} &{M} \ar@{=}[d] \\
A'' \ar@{>->}[r]_-{\alpha''} &{B''} \ar@{->>}[r]_-{\beta''} &{N'} \ar@{>->}[r]_-{\gamma'} &{C'} \ar@{->>}[r]_-{\pi'} &{M}
}}
\end{aligned}
\]
of $\mathcal{E}'$ along $g$ collapses by means of a morphism
\[
\xymatrixcolsep{2.5pc}
\xymatrix{
0 \ar[r] \ar[d] &{L} \ar[d]_-{\chi} \ar@{=}[r] &{L} \ar[d]_-{\beta''\chi} \ar@{>->}[r]^-{\sigma} &{X} \ar@{->>}[r]^-{\zeta=\pi'\tau} \ar@{->>}[d]^-{\tau} &{M} \ar@{=}[d] \\
A'' \ar@{>->}[r]_-{\alpha''} &{B''} \ar@{->>}[r]_-{\beta''} &{N'} \ar@{>->}[r]_-{\gamma'} &{C'} \ar@{->>}[r]_-{\pi'} &{M.}
}
\]
Consider the diagram
\[
\xymatrixcolsep{1.5pc}
\xymatrixrowsep{1.5pc}
\xymatrix{
A \ar[rr]^{\overline{\alpha}} \ar@{>->}[rd]_{f} \ar[dd] &\ &{P} \ar[rd]^{\overline{\chi}} \ar[dd]_(.70){\overline{g}} \ar[rr]^{\overline{g}} &\ &{L} \ar[rd]^{\beta''\chi} \ar[rr]^{\sigma} \ar@{=}[dd] &\ &{X} \ar@{->>}[rr]^{\zeta} \ar@{=}[dd] \ar@{->>}[rd]^{\tau} &\ &{M}  \ar@{=}[rd]  \ar@{=}[dd] &\ \\
&{A'} \ar@{->>}[dd]_(.70){g} \ar@{>->}[rr]_(.60){\alpha'} &\ &{B'} \ar[dd]^(.70){g'} \ar@{->>}[rr]_(.70){\beta'} &\ &{N'} \ar@{=}[dd] \ar@{>->}[rr]_(.70){\gamma'} &\ &{C'} \ar@{=}[dd] \ar@{->>}[rr]_(.70){\pi'} &\ &{M}  \ar@{=}[dd] \\
0 \ar[rr] \ar[rd] &\ &{L} \ar[rd]_{\chi} \ar@{=}[rr] &\ &{L} \ar[rd]_{\beta''\chi} \ar@{>->}[rr]^(.70){\sigma} &\ &{X} \ar@{->>}[rd]_{\tau} \ar@{->>}[rr]^(.70){\zeta} &\ &{M}  \ar@{=}[rd] &\ \\
&{A''} \ar@{>->}[rr]_-{\alpha''} &\ &{B''} \ar@{->>}[rr]_-{\beta''} &\ &{N'} \ar@{>->}[rr]_-{\gamma'} &\ &{C'} \ar@{->>}[rr]_-{\pi'} &\ &{M,} \\
}
\]
where the square
\[
\xymatrix{
 &{P} \pullback \ar[r]^-{\overline{\chi}} \ar[d]_-{\overline{g}} &{B'} \ar[d]^-{g'} \\
 &{L} \ar[r]_-{\chi} &{B''}
}
\]
is a pullback by construction and $\overline{\alpha}$ is induced by the universal property of the pullback. Then, as in the proof of the inclusion $Ker(g^\ast)\subseteq  Im(f^\ast)$ for the exactness at $\mathrm{SExt}_{reg}(M,A')$, one proves that $\overline{g}$ is a regular Schreier extension (by proving that so is $g'$) and that $\overline{\alpha}$ is a kernel of $\overline{g}$. We conclude that
\[ \xymatrix{\mathcal{E}:A \ar@{>->}[r]^-{\overline{\alpha}} &{P} \ar@{->>}[r]^-{\overline{g}} &{L} \ar@{>->}[r]^-{\sigma} &{X} \ar@{->>}[r]^-{\zeta} &{M} } \]
is indeed a left regular Schreier $2$-extension of $M$ by $A$.

Consider now the push forward
\[
\begin{aligned}
{
\xymatrixcolsep{0.5pc}
\xymatrixrowsep{1.8pc}
\xymatrix{
{\mathcal{E}} &:\\
{f^\ast(\mathcal{E})} &:
}}
{
\xymatrix{
A \ar@{>->}[d]_-f \ar@{>->}[r]^-{\overline{\alpha}} &{P}\ar[d]_-{f'} \ar@{->>}[r]^-{\overline{g}} &{L} \ar@{=}[d] \ar@{>->}[r]^-{\sigma} &{X} \ar@{=}[d] \ar@{->>}[r]^-{\zeta} &{M} \ar@{=}[d] \\
A' \ar@{>->}[r]_-{\nu} &{Q} \ar@{->>}[r]_-{\rho} &{L} \ar@{>->}[r]_-{\sigma} &{X} \ar@{->>}[r]_-{\zeta} &{M}
}}
\end{aligned}
\]
of $\mathcal{E}$ along $f$. By the universal property of the push forward, there exists a unique morphism $r$ making the following diagram commute
\[
\xymatrix{
A \ar@{>->}[d]_-f \ar@{>->}[r]^-{\overline{\alpha}} &{P} \ar@/^1pc/[dd]^(.70){\overline{\chi}} \ar[d]_-{f'} \ar@{->>}[r]^-{\overline{g}} &{L} \ar@{=}[d] \ar@{>->}[r]^-{\sigma} &{X} \ar@{=}[d] \ar@{->>}[r]^-{\zeta} &{M} \ar@{=}[d] \\
A' \ar@{=}[d] \ar@{>->}[r]_-{\nu} &{Q} \ar@{.>}[d]_{\exists! r} \ar@{->>}[r]_-{\rho} &{L} \ar[d]^{\beta''\chi} \ar@{>->}[r]_-{\sigma} &{X} \ar@{->>}[d]^{\tau} \ar@{->>}[r]_-{\zeta} &{M} \ar@{=}[d] \\
A' \ar@{>->}[r]_-{\alpha'} &{B'} \ar@{->>}[r]_-{\beta'} &{N'} \ar@{>->}[r]_-{\gamma'} &{C'} \ar@{->>}[r]_-{\pi'} &{M,}
}
\]
which shows in particular that there is a morphism $f^\ast(\mathcal{E})\rightarrow \mathcal{E'}$. Thus $[\mathcal{E}']=f^\ast\big([\mathcal{E}]\big)$ in $ {\mathrm{SExt}}^2_{reg}(M,A')$, and we are done.
\end{itemize}
\end{proof}
\section*{Acknowledgements}
{\small
This work was supported by the Shota Rustaveli National Science Foundation of Georgia (SRNSFG), through grant FR-24-9660, ``Categorical methods for the study of cohomology theory of monoid-like structures: an approach through Schreier extensions''.

The authors acknowledge financial support by the Centre for Mathematics of the University of Coimbra (CMUC, https://doi.org/10.54499/UID/00324/2025) under the Portuguese Foundation for Science and Technology (FCT), Grants UID/00324/2025 and UID/PRR/00324/2025.

The second author acknowledges financial support by CDRSP and ESTG from the Polytechnic of Leiria via the project CDRSP Funding (DOI: 10.544\-99/UID/04044/2025) and ARISE funding (DOI: 10.54499/LA/P/0112/2020) under the Portuguese Foundation for Science and Technology (FCT), and by the project Fruit.PV.

The first and third authors are members of the Gruppo Nazionale per le Strutture Algebriche, Geometriche e le loro Applicazioni (GNSAGA) dell'Istituto Nazionale di Alta Matematica ``Francesco Severi''.}

\end{document}